\documentclass[12pt]{amsart}
\usepackage{amssymb}
\usepackage{amsmath}
\usepackage{amsfonts}
\usepackage{graphicx}
\newtheorem{theorem}{Theorem}
\theoremstyle{plain}

\newtheorem{corollary}{Corollary}

\newtheorem{definition}{Definition}
\newtheorem{example}{Example}

\newtheorem{lemma}{Lemma}

\newtheorem{proposition}{Proposition}
\newtheorem{remark}{Remark}

\numberwithin{equation}{section}
\begin{document}
\title[Intermediate Subalgebras in Almost $f$-Algebras]{Intermediate Subalgebras of Archimedean Almost $f$-Algebras: Modulus
Modularity, Localization, and Maximal Ideals}
\author{Mohamed Ali Toumi}
\address{Laboratoire d'Ing\'{e}nierie Math\'{e}matique LIM, Ecole Polytechnique de
Tunisie, D\'{e}partement de Math\'{e}matiques, Facult\'{e} des Sciences de
Bizerte, Universit\'{e} de Carthage, Carthage, Tunisia}
\email{mohamedali.toumi@fsb.ucar.tn}
\author{Zied Jbeli}
\address{Department of Information Technology, Higher Institute of Technological
Studies of Kef, University Campus, Boulifa 7100 Kef, Tunisia}
\email{zied.jbeli@fsb.ucar.tn}

\begin{abstract}
Classical characterizations of intermediate subalgebras in $C(X)$ and
lattice-ordered algebras rely heavily on a multiplicative unit, bounded
inversion, semiprimeness, and Stone--\v{C}ech compactifications. To unify and
extend this theory to arbitrary Archimedean almost $f$-algebras without
assuming a unit or semiprimeness, we introduce \emph{$I$-modulus modularity}
relative to an order ideal $I$: a subalgebra $M$ of $A$ is $I$-modulus modular
if every $f\in M$ admits $h\in I$ satisfying $\left\vert f\right\vert
=\left\vert f\right\vert h+h$. Across all Archimedean almost $f$-algebras,
self-modulus modularity ($I=M$) coincides with bounded quasi-inversion
closedness, and in $f$-algebras with the invertibility of $Id_{A}%
+\pi_{\left\vert f\right\vert }$ in $\mathrm{Orth}(A)$. Using the cubic
inequality $\left\vert f\right\vert ^{3}\leq\lambda f^{2}$, we show that the
bounded elements $A_{b}$ form an order-ideal subalgebra that is minimal among
all ideals $I$ for which $A$ is $I$-modulus modular.

In Archimedean $f$-algebras, every $I$-intermediate, $I$-modulus modular
subalgebra is automatically an order ideal and admits a unit-free
representation as a ring of orthomorphism fractions of $I\cap A_{b}$,
generalizing the theorem of Dom\'{\i}nguez, G\'{o}mez-P\'{e}rez, and Mulero.
In general almost $f$-algebras, we characterize the order-ideal property via a
sharp square-zero ideal obstruction and show it cannot be dropped. Finally, an
order-Lipschitz bound for the canonical map $\Phi(f)=h$ yields stability under
relative uniform closures, establishes that the family of $I$-intermediate,
$I$-modulus modular subalgebras forms a spatial frame, provides purely
order-algebraic generalizations of Ghosh and of Redlin and Watson, and
describes localized and intermediate subalgebras of $\mathrm{Orth}(E)$ and
universal completions $E^{u}$.
\end{abstract}
\maketitle

\section{Introduction}

The interplay between order and multiplication in lattice-ordered algebras
often comes into sharp focus through the structure of their intermediate
subalgebras. For continuous functions on a topological space $X$, subalgebras
sitting between $C_{b}(X)$ and $C(X)$ have been studied extensively (see,
e.g., \cite{1, 2, 11, 12, 13, 14, 15, 17, 18}). A classical result of
Dom\'{\i}nguez, G\'{o}mez-P\'{e}rez, and Mulero \cite{8} establishes that
every subalgebra between $C_{b}(X)$ and $C(X)$ is automatically an order ideal
of $C(X)$ and can be realized as a ring of fractions of $C_{b}(X)$.
Dom\'{\i}nguez \cite{10} later extended this order-ideal property to
Archimedean unital $f$-algebras: if $A$ has a multiplicative identity $e$ and
is bounded inversion closed (in the sense of Henriksen and Johnson \cite{13}),
then every subalgebra containing the principal order ideal
\[
A_{b}=\{f\in A:\left\vert f\right\vert \leq\lambda e\text{ for some }%
\lambda>0\}
\]
is an order ideal of $A$. More recently, Dom\'{\i}nguez and Mulero \cite{9}
showed that such intermediate subalgebras inherit bounded inversion closedness
as well.

To dispense with the multiplicative unit, Boulabiar \cite{5} turned to bounded
quasi-inversion closedness in Archimedean semiprime $f$-algebras,
characterizing bounded elements via the quadratic inequality $f^{2}\leq
\lambda\left\vert f\right\vert $ and showing that every intermediate
subalgebra $A_{b}\subset M\subset A$ is an order ideal. Related connections
between order ideals and ring ideals in lattice-ordered algebras have also
been studied recently through submultiplicative lattice seminorms by Boulabiar
and Souissi \cite{6}. Even so, four natural questions remain open:

\begin{enumerate}
\item \textit{Beyond semiprimeness and $f$-algebras:} Can the order-ideal
property of intermediate subalgebras, together with a well-behaved notion of
bounded elements $A_{b}$, be developed without semiprimeness, and even beyond
$f$-algebras in the wider class of Archimedean almost $f$-algebras?

\item \textit{Localization to arbitrary order ideals:} Rather than restricting
attention to subalgebras containing $A_{b}$, what unit-free algebraic
condition forces a subalgebra containing an arbitrary order ideal $I$ to be an
order ideal and to admit a ring-of-fractions description?

\item \textit{Stability and global lattice structure:} How do such subalgebras
behave under relative uniform closures, and what is the lattice structure of
the family of all such subalgebras anchored at a fixed ideal $I$?

\item \textit{Stone--\v{C}ech-free maximal-ideal duality:} Can classical
topological descriptions of maximal ideals in intermediate subalgebras of
$C(X)$, such as the hull-kernel intersection theorem (the $C_{b}(X)$ case) of
Acharyya, Chattopadhyay, and Ghosh \cite{1} and the homeomorphism
$\mathrm{Max}(M)\cong\beta X$ of Redlin and Watson \cite{18}, be established
purely order-algebraically, without recourse to $\beta X$ or $z$-filters?
\end{enumerate}

Removing the multiplicative unit, semiprimeness, and the $C(X)$ setting
introduces genuine structural obstructions. Without a unit $e$, neither the
principal ideal condition $\left\vert f\right\vert \leq\lambda e$ nor the
bounded inverse $(\left\vert f\right\vert +e)^{-1}$ is available. Beyond
$f$-algebras, the quadratic boundedness condition $f^{2}\leq\lambda\left\vert
f\right\vert $ fails to define even a vector subspace or an order ideal
(Remark 1), requiring instead the cubic inequality $\left\vert f\right\vert
^{3}\leq\lambda f^{2}$; moreover, the square-zero ideal $N_{2}(A)$ creates a
sharp obstruction to the order-ideal property that cannot be removed (Example
7). Finally, in the absence of an underlying topological space $X$, the
Stone--\v{C}ech compactification $\beta X$ must be replaced by an intrinsic
order-algebraic mechanism.

We overcome these obstructions by introducing a unit-free condition called
$I$\textit{-modulus modularity}. Given an order ideal $I$ of an Archimedean
almost $f$-algebra $A$, we say that a subalgebra $M$ of $A$ is $I$%
\textit{-modulus modular in $A$} if for every $f\in M$ there exists $h\in I$
satisfying
\[
\left\vert f\right\vert =\left\vert f\right\vert h+h,
\]
and $I$\textit{-intermediate in $A$} if $I\subset M\subset A$. When $M$ is
$M$-modulus modular, we refer to it as \textit{self-modulus modular}. This
identity captures both bounded inversion in unital $f$-algebras and bounded
quasi-inversion in arbitrary almost $f$-algebras, while simultaneously
producing a canonical inverse $(Id_{A}+\pi_{\left\vert f\right\vert }%
)^{-1}=Id_{A}-\pi_{h}$ in $\mathrm{Orth}(A)$ in the setting of $f$-algebras.
Moreover, the assignment $\Phi:f\mapsto h$ is monotone, $1$-Lipschitz in the
order sense, subadditive, and quadratically controlled, allowing us to link
the algebraic, lattice, relative uniform, and maximal-ideal structures of $A$
without assuming a unit or semiprimeness.

After fixing notation and reviewing preliminary facts in Section 2, where we
also note that the square-zero ideal $N_{2}(A)=\mathrm{Ann}(A)$ is
$(ru)$-closed and that $A/N_{2}(A)$ is an Archimedean $f$-algebra, we develop
the core properties of $I$-modulus modularity in Section 3. There we prove
that self-modulus modular subalgebras are vector sublattices and coincide with
bounded quasi-inversion closed subalgebras across all Archimedean almost
$f$-algebras (as well as with the invertibility of $Id_{A}+\pi_{\left\vert
f\right\vert }$ in $\mathrm{Orth}(A)$ when $A$ is an $f$-algebra). Using the
cubic condition $\left\vert f\right\vert ^{3}\leq\lambda f^{2}$, we show that
$A_{b}$ is a subalgebra and an order ideal, establish its universal minimality
among ideals $I$ for which $A$ is $I$-modulus modular, and derive the
order-Lipschitz continuity of $\Phi$ together with permanence under relative
uniform closures.

Section 4 takes up $I$-intermediate subalgebras: in Archimedean $f$-algebras,
every $I$-intermediate, $I$-modulus modular subalgebra $M$ is shown to be an
order ideal and a unit-free ring of orthomorphism fractions $M=\mathcal{S}%
^{-1}(I\cap A_{b})$, extending \cite{8} and recovering \cite[Theorem 4]{5}; in
general Archimedean almost $f$-algebras, we characterize the order-ideal
property via $A_{M}\cap N_{2}(A)\subset M$, provide a counterexample when
$N_{2}(A)\not\subset M$, and prove inheritance of bounded quasi-inversion
closedness. We then apply these results in Section 5 to localized and
intermediate subalgebras of $\mathrm{Orth}(E)$ and of the universal completion
$E^{u}$. Finally, Section 6 analyzes the global order and spectral structure
of the family $\mathcal{M}_{I}(A)$ of all $I$-intermediate, $I$-modulus
modular subalgebras. We show that $\mathrm{Alg}(I)$ is automatically an order
ideal and that $\mathcal{M}_{I}(A)$ forms a spatial frame between
$\mathrm{Alg}(I)$ and $A_{\mathrm{mod}}(I)=\Phi^{-1}(I)$, illustrated by
concrete examples in $C(\mathbb{R})$. Using $\Phi$ and the hull-kernel
spectrum of $\mathcal{M}_{I}(A)$ in place of $\beta X$, we obtain purely
order-algebraic generalizations of the maximal-ideal space homeomorphism
$\mathrm{Max}(M)\cong\mathrm{Max}(A_{b})$ of Redlin and Watson \cite{18}
(Theorem 19).

\section{Preliminaries}

This section gathers the basic definitions and standard facts on Archimedean
vector lattices, relative uniform convergence, orthomorphisms, $f$-algebras,
and almost $f$-algebras needed throughout the paper. In particular, we confirm
that the square-zero ideal $N_{2}(A)$ is $(ru)$-closed and that the quotient
$A/N_{2}(A)$ is an Archimedean $f$-algebra.

Recall that a \textit{vector lattice} is a \textit{partially ordered vector
space} in which every pair of elements has a supremum and an infimum. A vector
lattice $A$ is called \textit{Archimedean} if for any $f\in A$ and any $0\leq
g\in A,$ $nf\leq g$ for all $n\in\mathbb{N}$ implies $f\leq0$. Throughout this
paper, all vector lattices under consideration are assumed to be Archimedean
and $A^{+}=\left\{  f\in A:f\geq0\right\}  $ denotes the positive cone of $A.$

A sublattice $I$ of a vector lattice $A$ is termed an \textit{order ideal} if
it follows from $\left\vert g\right\vert \leq\left\vert f\right\vert $ and
$f\in I$ that $g\in I$. The \textit{order ideal} generated by a single element
$f$ is denoted by $A_{f}.$ An order ideal $I$ is called a \textit{band} if
every subset $J$ of $I$ such that $\sup(J)=f\in A$ implies that $f\in I.$ For
each subset $J$ of $A,$
\[
J^{d}=\left\{  f\in A:\left\vert f\right\vert \wedge\left\vert g\right\vert
=0\text{ for all }g\in J\right\}
\]
is called the \textit{orthogonal band} of $J.$ The set $J^{dd}$ is named the
band generated by $J.$ A subset $I$ is said to be order dense in $A$ whenever
$I^{dd}=A$ (or equivalently, $I^{d}=\left\{  0\right\}  $). We refer the
reader to the standard monographs \cite{3, 16}.

For $u\in A^{+},$ a sequence $(f_{n})_{n\in\mathbb{N}}$ in a vector lattice
$A$ is said to be $u$\textit{-relatively uniformly convergent} to $f$
(shortly, $f_{n}\longrightarrow f$ $(u)$) whenever for every $\epsilon>0,$
there exists $n_{\epsilon}\in\mathbb{N}$ such that $\left\vert f_{n}%
-f\right\vert \leq\epsilon u$ for all $n\geq n_{\epsilon}.$ If $f_{n}%
\longrightarrow f$ $(u)$ for some $u\in A^{+},$ then $(f_{n})_{n\in\mathbb{N}%
}$ is called \textit{relatively uniformly convergent} to $f$ (shortly,
$f_{n}\longrightarrow f$ $(ru)$). In addition, relatively uniform limits are
unique whenever $A$ is Archimedean. A sequence $(f_{n})_{n\in\mathbb{N}}$ is
called \textit{relatively uniform Cauchy} if the double sequence $(f_{n}%
-f_{m})_{(n,m)\in\mathbb{N}\times\mathbb{N}}$ is relatively uniformly
convergent to zero. Next, a vector lattice is said to be \textit{relatively
uniformly complete} (shortly, $(ru)$\textit{-complete}) if every relatively
uniform Cauchy sequence is relatively uniformly convergent. We say that a
subset $D$ of $A$ is \textit{relatively uniformly closed} (abbreviated
$(ru)$\textit{-closed}) if for each sequence $\left(  f_{n}\right)
_{n\in\mathbb{N}}$ in $D$ with $f_{n}\longrightarrow f$ $(ru)$ we have $f\in
D.$ The \textit{relative uniform topology} is defined by collecting the
relatively uniformly closed sets in $A$. For more details, see \cite{16}.

Throughout this paper, all $f$-algebras and almost $f$-algebras under
consideration are assumed to be Archimedean. Following \cite{4}, a
lattice-ordered algebra $A$ (shortly, $\ell$\textit{-algebra}) is an
\textit{associative} real algebra which is simultaneously a vector lattice
such that $fg\in A^{+}$ whenever $f,g\in A^{+}.$ The set of \textit{nilpotent
elements} of $A$ is denoted by $N(A).$ Moreover, if $N(A)=\{0\},$ then $A$ is
called \textit{semiprime.} An $\ell$-algebra $A$ is said to be an
$f$\textit{-algebra} whenever
\[
f\wedge g=0\text{ yields }(fh)\wedge g=(hf)\wedge g=0\text{ for all }h\in
A^{+}.
\]
Note that every Archimedean $f$-algebra is associative and commutative. If $A$
is an $f$-algebra, then $A/N(A)$ is an Archimedean semiprime $f$-algebra.

An $\ell$-algebra $A$ is called an \textit{almost $f$-algebra} if
\[
f\wedge g=0\text{ implies }fg=0\text{ for all }f,g\in A.
\]

\textit{- Commutativity:} Every Archimedean almost $f$-algebra is commutative
(see \cite[Theorem 2.15]{4}).

\textit{- Positive squares:} For every $f\in A$, $f^{+}f^{-}=0$, which yields
$f^{2}=\left\vert f\right\vert ^{2}\geq0.$

In an almost $f$-algebra $A,$ the set of square-zero elements is defined by
\[
N_{2}(A)=\{f\in A:f^{2}=0\}=\{f\in A:fg=0\text{ for all }g\in A\}.
\]

The following standard observation follows directly from the continuity of the
lattice operations and multiplication with respect to $(ru)$-convergence.

\begin{lemma}
If $A$ is an Archimedean almost $f$-algebra, then $N_{2}(A)$ is an
$(ru)$-closed order ideal of $A$ and $B=A/N_{2}(A)$ is an Archimedean $f$-algebra.
\end{lemma}

Next, we recall the notions of lattice homomorphisms and orthomorphisms. Let
$A$ and $B$ be vector lattices. A linear map $T:A\longrightarrow B$ is called
a \textit{lattice homomorphism} (or \textit{Riesz homomorphism}) if $T(f\vee
g)=T(f)\vee T(g)$ for all $f,g\in A$. Equivalently, $T$ is a lattice
homomorphism if and only if $\left\vert T(f)\right\vert =T\left(  \left\vert
f\right\vert \right)  $ for all $f\in A.$ A positive linear operator
$T:A\longrightarrow A$ is called a \textit{positive orthomorphism} whenever
$f\wedge g=0$ implies $T(f)\wedge\left\vert g\right\vert =0$ for all $f,g\in
A^{+}.$ An \textit{orthomorphism} $T$ is the difference of two positive
orthomorphisms. The collection of all orthomorphisms on $A$ is denoted by
$\mathrm{Orth}(A).$ The \textit{center} of $A,$ denoted by $Z(A)$, is defined
as the principal order ideal generated by $Id_{A}$ in $\mathrm{Orth}(A).$
Furthermore, if $A$ is an $f$-algebra, every element $f\in A$ induces a
canonical multiplication operator $\pi_{f}\in\mathrm{Orth}(A)$, which is
defined by $\pi_{f}(g)=fg$ for all $g\in A.$ For more details, see \cite{3, 7}.

Throughout the paper, we assume familiarity with the basic theory of vector
lattices, orthomorphisms, and $f$-algebras; for unexplained terminology and
standard results, we refer to \cite{3, 7, 16}.

\section{$I$-Modulus Modularity, Bounded Elements, and Orthomorphism
Inversion}

Standard characterizations of intermediate subalgebras rely either on bounded
inversion closedness in the unital setting or on quasi-inversion closedness
when the algebra is semiprime. To remove the assumptions of a multiplicative
identity and semiprimeness simultaneously, we localize the relation
$\left\vert f\right\vert =\left\vert f\right\vert h+h$ relative to a fixed
order ideal $I$ of an Archimedean almost $f$-algebra $A.$ Below, we formalize
this notion, establish its permanence and lattice properties, and connect it
to bounded inversion, bounded quasi-inversion, orthomorphism inversion, the
bounded ideal $A_{b},$ and relative uniform closures.

\begin{definition}
Let $A$ be an almost $f$-algebra, let $I$ be an order ideal of $A$, and let
$M$ be a subalgebra of $A.$ We say that $M$ is $I$-modulus modular in $A$ if
for every $f\in M$, there exists $h\in I$ such that
\[
\left\vert f\right\vert =\left\vert f\right\vert h+h.
\]
\end{definition}

\begin{definition}
Let $A$ be an almost $f$-algebra, and let $M$ be a subalgebra of $A.$ We say
that $M$ is self-modulus modular in $A$ if for every $f\in M$, there exists
$h\in M$ such that
\[
\left\vert f\right\vert =\left\vert f\right\vert h+h.
\]
\end{definition}

The following proposition collects the basic uniqueness and permanence
properties of $I$-modulus modular and self-modulus modular subalgebras.

\begin{proposition}
\label{prop:perm} Let $A$ be an almost $f$-algebra. Then the following
statements are valid:\newline$(i)$ For each $f\in A,$ there is at most one
element $h\in A$ such that $\left\vert f\right\vert =\left\vert f\right\vert
h+h$.\newline$(ii)$ If $\{M_{\gamma}\}_{\gamma\in\Gamma}$ is a family of
self-modulus modular subalgebras of $A$, then $\bigcap_{\gamma\in\Gamma
}M_{\gamma}$ is a self-modulus modular subalgebra of $A$.\newline$(iii)$ If
$M$ is a subalgebra of $A$ and $\{I_{\gamma}\}_{\gamma\in\Gamma}$ is a family
of order ideals of $A$ such that $M$ is $I_{\gamma}$-modulus modular for every
$\gamma\in\Gamma$, then $M$ is $\left(  \bigcap_{\gamma\in\Gamma}I_{\gamma
}\right)  $-modulus modular in $A$.\newline$(iv)$ If $\varphi:A\longrightarrow
B$ is an algebra and lattice homomorphism into an almost $f$-algebra $B$, and
$M$ is self-modulus modular in $A,$ then $\varphi(M)$ is self-modulus modular
in $B.$
\end{proposition}

\begin{proof}
$(i)$ Let $f\in A$ such that
\[
\left\vert f\right\vert =\left\vert f\right\vert h_{1}+h_{1}=\left\vert
f\right\vert h_{2}+h_{2}
\]
for some $h_{1},h_{2}\in A.$ It follows that
\begin{equation}
\left(  h_{1}-h_{2}\right)  +\left\vert f\right\vert \left(  h_{1}%
-h_{2}\right)  =0. \tag{1}
\end{equation}
Since $\left\vert f\right\vert h_{1}=\left\vert f\right\vert -h_{1},$
multiplying $(1)$ by $h_{1}$ gives
\begin{align*}
0  &  =h_{1}\left(  h_{1}-h_{2}\right)  +(\left\vert f\right\vert
h_{1})\left(  h_{1}-h_{2}\right) \\
&  =h_{1}\left(  h_{1}-h_{2}\right)  +(\left\vert f\right\vert -h_{1})\left(
h_{1}-h_{2}\right) \\
&  =\left\vert f\right\vert (h_{1}-h_{2}).
\end{align*}
Consequently,
\[
\left(  h_{1}-h_{2}\right)  =-\left\vert f\right\vert \left(  h_{1}%
-h_{2}\right)  =0.
\]
Therefore $h_{1}=h_{2}.$

$(ii)$ Let $f\in\bigcap_{\gamma\in\Gamma}M_{\gamma}.$ For each $\gamma
\in\Gamma,$ there exists $h_{\gamma}\in M_{\gamma}$ such that $\left\vert
f\right\vert =\left\vert f\right\vert h_{\gamma}+h_{\gamma}.$ In view of
$(i),$ all $h_{\gamma}$ coincide with a single element $h\in\bigcap_{\gamma
\in\Gamma}M_{\gamma}.$

$(iii)$ Follows immediately from $(i).$

$(iv)$ Let $f\in M.$ Since $M$ is self-modulus modular in $A,$ there exists
$h\in M$ such that $\left\vert f\right\vert =\left\vert f\right\vert h+h.$
Given that $\varphi$ is an algebra and lattice homomorphism into $B$, it
follows that
\begin{align*}
\left\vert \varphi(f)\right\vert  &  =\varphi(\left\vert f\right\vert )\\
&  =\varphi(\left\vert f\right\vert h)+\varphi(h)\\
&  =\varphi(\left\vert f\right\vert )\varphi(h)+\varphi(h)
\end{align*}
with $\varphi(h)\in\varphi(M).$ Therefore $\varphi(M)$ is self-modulus modular
in $B.$
\end{proof}

We illustrate these definitions with several unital and non-unital examples.

\begin{example}
Let $A$ be an $(ru)$-complete $f$-algebra with a multiplicative unit $e,$ and
let $M$ be a subalgebra of $A.$ Then $M$ is $A_{M}$-modulus modular, where
$A_{M}$ denotes the order ideal generated by $M$ in $A$. Indeed, let $f\in M.$
Since $A$ is an $(ru)$-complete unital $f$-algebra, it follows from
\cite[Theorem 11.1]{7} that $A$ is bounded inversion closed. As $\left\vert
f\right\vert +e\geq e$, the element $\left\vert f\right\vert +e$ is invertible
in $A,$ and its inverse satisfies $\left(  \left\vert f\right\vert +e\right)
^{-1}\geq0$. Multiplying $e\leq\left\vert f\right\vert +e$ by $\left(
\left\vert f\right\vert +e\right)  ^{-1}$ yields
\begin{equation}
0\leq\left(  \left\vert f\right\vert +e\right)  ^{-1}\leq e. \tag{2}
\end{equation}
Take $h=\left\vert f\right\vert \left(  \left\vert f\right\vert +e\right)
^{-1}$ in $A.$ Multiplying $(2)$ by $\left\vert f\right\vert \geq0$ gives
$0\leq h\leq\left\vert f\right\vert .$ It follows that $h\in A_{\left\vert
f\right\vert }\subset A_{M}.$ Moreover,
\[
\left\vert f\right\vert h+h=\left(  \left\vert f\right\vert +e\right)
h=\left(  \left\vert f\right\vert +e\right)  \left\vert f\right\vert \left(
\left\vert f\right\vert +e\right)  ^{-1}=\left\vert f\right\vert .
\]
Therefore $M$ is $A_{M}$-modulus modular in $A$.
\end{example}

\begin{example}
Let $A$ be an $(ru)$-complete $f$-algebra with a multiplicative unit $e,$ and
let $M$ be a subalgebra of $A$ which is also an order ideal of $A.$ Then $M$
is self-modulus modular in $A.$ Indeed, since $M$ is an order ideal of $A,$ we
have $A_{M}=M.$ By Example 1, $M$ is $A_{M}$-modulus modular in $A,$ and hence
self-modulus modular in $A$.
\end{example}

\begin{example}
Let $X$ be a non-compact, locally compact Hausdorff space, and let
$A=C_{0}(X)$ denote the space of all real-valued continuous functions on $X$
vanishing at infinity, equipped with the pointwise algebraic and lattice
operations. Then $A$ is a non-unital, $(ru)$-complete, semiprime $f$-algebra.
Let $M=C_{c}(X)$ be the subspace of all continuous functions on $X$ with
compact support. Clearly, $M$ is simultaneously a subalgebra and an order
ideal of $A.$ For any $f\in C_{c}(X),$ we define $h:X\longrightarrow
\mathbb{R}$ by
\[
h\left(  x\right)  =\frac{\left\vert f(x)\right\vert }{\left\vert
f(x)\right\vert +1}\text{ for all }x\in X.
\]
Since $\left\vert f\right\vert $ is continuous and $\left\vert f(x)\right\vert
+1\geq1$ for every $x\in X,$ $h$ is continuous on $X.$ Moreover,
\[
0\leq h(x)\leq\left\vert f(x)\right\vert \text{ for all }x\in X,
\]
and hence $\mathrm{supp}(h)=\mathrm{supp}(f)$ is compact. Therefore $h\in
C_{c}(X).$ In addition, for every $x\in X,$
\begin{align*}
\left\vert f(x)\right\vert h(x)+h(x)  &  =\left(  \left\vert f(x)\right\vert
+1\right)  h(x)\\
&  =\left(  \left\vert f(x)\right\vert +1\right)  \frac{\left\vert
f(x)\right\vert }{\left\vert f(x)\right\vert +1}\\
&  =\left\vert f(x)\right\vert .
\end{align*}
Therefore $\left\vert f\right\vert =\left\vert f\right\vert h+h$ in
$C_{0}(X).$ Thus $C_{c}(X)$ is self-modulus modular in $C_{0}(X).$
\end{example}

The next example extends Example 1 to arbitrary $(ru)$-complete semiprime
$f$-algebras without assuming a unit.

\begin{example}
Let $A$ be an $(ru)$-complete semiprime $f$-algebra, and let $M$ be a
subalgebra of $A$. Then $M$ is $A_{M}$-modulus modular in $A.$ To see this,
consider the canonical map
\[
\begin{array}
[c]{cccc}
\psi: & A & \longrightarrow & \mathrm{Orth}(A)\\
& f & \mapsto & \pi_{f}
\end{array}
\]
where $\pi_{f}(x)=fx$ for all $x\in A.$ Since $A$ is a semiprime $f$-algebra,
$\psi$ is an injective algebra and lattice homomorphism. Moreover, as $A$ is
$(ru)$-complete, it follows from \cite[Theorem 9.5]{7} that $\mathrm{Orth}(A)$
is an $(ru)$-complete unital $f$-algebra with multiplicative unit $Id_{A},$
and hence is bounded inversion closed. Let $f\in M.$ As $\pi_{\left\vert
f\right\vert }+Id_{A}\geq Id_{A}$, the inverse $\left(  \pi_{\left\vert
f\right\vert }+Id_{A}\right)  ^{-1}$ exists in $\mathrm{Orth}(A)$ and is
positive. Set $\pi_{0}=\pi_{\left\vert f\right\vert }\left(  \pi_{\left\vert
f\right\vert }+Id_{A}\right)  ^{-1}\in\mathrm{Orth}(A).$ Clearly, $0\leq
\pi_{0}\leq Id_{A}.$ Moreover, we have
\begin{align*}
\pi_{\left\vert f\right\vert }\pi_{0}+\pi_{0}  &  =\left(  \pi_{\left\vert
f\right\vert }+Id_{A}\right)  \pi_{0}\\
&  =\left(  \pi_{\left\vert f\right\vert }+Id_{A}\right)  \pi_{\left\vert
f\right\vert }\left(  \pi_{\left\vert f\right\vert }+Id_{A}\right)  ^{-1}\\
&  =\pi_{\left\vert f\right\vert }.
\end{align*}
Since $\pi_{\left\vert f\right\vert }\pi_{0}=\pi_{0}\pi_{\left\vert
f\right\vert }=\pi_{\pi_{0}(\left\vert f\right\vert )},$ we have
\[
\pi_{0}=\pi_{\left\vert f\right\vert }-\pi_{\pi_{0}(\left\vert f\right\vert
)}=\pi_{\left\vert f\right\vert -\pi_{0}(\left\vert f\right\vert )}.
\]
Putting $h=\left\vert f\right\vert -\pi_{0}(\left\vert f\right\vert ),$ we
have $\pi_{0}=\pi_{h}.$ On one hand, $0\leq\pi_{0}\leq Id_{A}$ implies
$0\leq\pi_{0}(\left\vert f\right\vert )\leq\left\vert f\right\vert $, whence
$0\leq h\leq\left\vert f\right\vert $. Consequently, $h\in A_{\left\vert
f\right\vert }\subset A_{M}$. On the other hand, we have
\[
\pi_{\left\vert f\right\vert }=\pi_{\left\vert f\right\vert }\pi_{h}+\pi
_{h}=\pi_{\left\vert f\right\vert h+h}.
\]
By the injectivity of $\psi,$ we conclude that $\left\vert f\right\vert
=\left\vert f\right\vert h+h$. Therefore $M$ is $A_{M}$-modulus modular in
$A.$
\end{example}

Clearly, every self-modulus modular subalgebra in $A$ is $I$-modulus modular
in $A$, for some order ideal $I$ of $A.$ The converse fails, however, as the
following example shows.

\begin{example}
Let $A=C(\mathbb{R})$ and let $M$ be the subalgebra of polynomial functions.
For every $f\in M,$ $\left\vert f\right\vert =\left\vert f\right\vert h+h,$
where $h=\left\vert f\right\vert \left(  \left\vert f\right\vert
+\mathbf{1}_{\mathbb{R}}\right)  ^{-1}\in A.$ Hence $M$ is $C_{b}(\mathbb{R}%
)$-modulus modular. For instance, if $f\in M$ is defined by $f(x)=x^{2},$ then
$h(x)=\frac{x^{2}}{x^{2}+1}$ for all $x\in\mathbb{R}.$ Notice that $h\in A,$
but $h\notin M.$ Therefore $M$ is $C_{b}(\mathbb{R})$-modulus modular but not
self-modulus modular.
\end{example}

We now examine self-modulus modular subalgebras more closely. A key first
consequence is that self-modulus modularity forces a subalgebra to be closed
under the lattice operations.

\begin{theorem}
Let $A$ be an almost $f$-algebra, and let $M$ be a self-modulus modular
subalgebra of $A.$ Then $M$ is a vector sublattice of $A.$
\end{theorem}

\begin{proof}
Let $f\in M.$ Since $M$ is self-modulus modular in $A$, there exists $h\in M$
such that
\begin{equation}
\left\vert f\right\vert =\left\vert f\right\vert h+h. \tag{3}
\end{equation}
Since $A$ is an almost $f$-algebra, $f^{+}\wedge f^{-}=0$ implies $f^{+}%
f^{-}=0,$ and hence
\[
f^{2}=(f^{+}-f^{-})^{2}=(f^{+})^{2}+(f^{-})^{2}=(f^{+}+f^{-})^{2}=\left\vert
f\right\vert ^{2}.
\]
Multiplying $\left\vert f\right\vert =\left\vert f\right\vert h+h$ by
$\left\vert f\right\vert $, we obtain
\[
f^{2}=\left\vert f\right\vert ^{2}=\left\vert f\right\vert ^{2}h+\left\vert
f\right\vert h=f^{2}h+\left\vert f\right\vert h,
\]
so $\left\vert f\right\vert h=f^{2}-f^{2}h.$ Consequently, $(3)$ yields
\[
\left\vert f\right\vert =\left(  f^{2}-f^{2}h\right)  +h.
\]
Since $M$ is a subalgebra of $A$ and $f,h\in M,$ it follows that $\left\vert
f\right\vert \in M$. Consequently, $M$ is a vector sublattice of $A.$
\end{proof}

Recall that if $A$ is a unital $f$-algebra with multiplicative identity $e,$
then $A$ is said to be bounded inversion closed (or to have the bounded
inversion property) if every element $f\in A$ satisfying $f\geq e$ is
invertible in $A.$ The next two propositions relate self-modulus modularity to
$(ru)$-completeness and bounded inversion closedness.

\begin{proposition}
Let $A$ be an $(ru)$-complete $f$-algebra. Then $A$ is self-modulus modular in
$A.$
\end{proposition}

\begin{proof}
Since $A$ is $(ru)$-complete, it follows from \cite[Theorems 9.4 and 9.5]{7}
that $\mathrm{Orth}(A)$ is an $(ru)$-complete unital $f$-algebra. Moreover,
according to \cite[Theorem 11.1]{7}, $\mathrm{Orth}(A)$ is bounded inversion
closed. For any $f\in A,$ the multiplication operator $\pi_{\left\vert
f\right\vert }\in\mathrm{Orth}(A)^{+},$ so $Id_{A}+\pi_{\left\vert
f\right\vert }\geq Id_{A}$ has an inverse $R\in\mathrm{Orth}(A)$ satisfying
$0\leq R\leq Id_{A}.$ Setting $h=R(\left\vert f\right\vert )\in A^{+},$ we
obtain
\[
\left\vert f\right\vert h+h=(Id_{A}+\pi_{\left\vert f\right\vert
})(R(\left\vert f\right\vert ))=\left\vert f\right\vert .
\]
\end{proof}

\begin{proposition}
\label{prop:unital-bic} Let $A$ be a unital $f$-algebra with multiplicative
identity $e.$ Then $A$ is self-modulus modular in $A$ if and only if $A$ is
bounded inversion closed.
\end{proposition}

\begin{proof}
$\left(  \Rightarrow\right)  $ Suppose that $A$ is self-modulus modular in
$A,$ and let $x\in A$ satisfy $x\geq e.$ Take $f=x-e\geq0,$ so that
$\left\vert f\right\vert =f$ and $x=\left\vert f\right\vert +e.$ Since $A$ is
self-modulus modular, there exists $h\in A$ such that
\[
\left\vert f\right\vert =\left\vert f\right\vert h+h.
\]
Then
\begin{align*}
x(e-h)  &  =(\left\vert f\right\vert +e)(e-h)\\
&  =\left\vert f\right\vert -\left\vert f\right\vert h+e-h\\
&  =e+(\left\vert f\right\vert -\left\vert f\right\vert h-h)\\
&  =e.
\end{align*}
By commutativity, $(e-h)x=e$ as well. Consequently, $x$ is invertible in $A$
with $x^{-1}=e-h.$ Hence $A$ is bounded inversion closed.

$\left(  \Leftarrow\right)  $ Assume that $A$ is bounded inversion closed, and
let $f\in A.$ Since $\left\vert f\right\vert +e\geq e,$ the element
$\left\vert f\right\vert +e$ is invertible in $A.$ Define $h=e-(\left\vert
f\right\vert +e)^{-1}\in A.$ Then
\begin{align*}
\left\vert f\right\vert h+h  &  =(\left\vert f\right\vert +e)h\\
&  =(\left\vert f\right\vert +e)(e-(\left\vert f\right\vert +e)^{-1})\\
&  =(\left\vert f\right\vert +e)-e\\
&  =\left\vert f\right\vert .
\end{align*}
Therefore $A$ is self-modulus modular in $A.$
\end{proof}

Following \cite{5}, let $A$ be an almost $f$-algebra; an element $f\in A$ is
called \textit{quasi-invertible} if there exists $f^{\ast}\in A$ satisfying
$f+f^{\ast}=ff^{\ast}$. Whenever such an element $f^{\ast}$ exists, it is
straightforward to verify that it is unique; we call it the quasi-inverse of
$f,$ and we denote by $Q(A)$ the set of all quasi-invertible elements of $A.$
Furthermore, $A$ is said to be \textit{bounded quasi-inversion closed} if
every $f\in A$ satisfying
\[
\left\vert f\right\vert \leq\left\vert f^{2}-f\right\vert
\]
belongs to $Q(A).$ We show first that this property coincides with
self-modulus modularity in semiprime $f$-algebras, and then extend the
equivalence to arbitrary Archimedean almost $f$-algebras.

\begin{theorem}
Let $A$ be a semiprime $f$-algebra. Then $A$ is bounded quasi-inversion closed
if and only if $A$ is self-modulus modular in $A$.
\end{theorem}

\begin{proof}
$\left(  \Rightarrow\right)  $ Suppose that $A$ is bounded quasi-inversion
closed. For every $f\in A,$ we have $-\left\vert f\right\vert \leq0.$
According to \cite[Lemma 1]{5}, there exists $h=\left(  -\left\vert
f\right\vert \right)  ^{\ast}\in A$ such that $-\left\vert f\right\vert
+h=-\left\vert f\right\vert h$ (i.e., $\left\vert f\right\vert =\left\vert
f\right\vert h+h$). Hence $A$ is self-modulus modular in $A.$

$\left(  \Leftarrow\right)  $ Assume that $A$ is self-modulus modular in $A$,
and let $f\in A$ satisfy $\left\vert f\right\vert \leq\left\vert
f^{2}-f\right\vert .$ Since $A$ is a semiprime $f$-algebra, we obtain
\[
f^{2}\leq\left(  f^{2}-f\right)  ^{2}=f^{4}-2f^{3}+f^{2}.
\]
Consequently,
\[
f^{2}(f^{2}-2f)\geq0.
\]
Take $g=f^{2}-2f.$ One has
\[
0\leq f^{2}gg^{-}=f^{2}\left(  g^{+}-g^{-}\right)  g^{-}=-f^{2}\left(
g^{-}\right)  ^{2}\leq0.
\]
Hence $\left(  fg^{-}\right)  ^{2}=f^{2}\left(  g^{-}\right)  ^{2}=0.$ In view
of $A$ being semiprime, we have $fg^{-}=0.$ Accordingly,
\[
-\left(  g^{-}\right)  ^{2}=gg^{-}=\left(  f^{2}-2f\right)  g^{-}=f\left(
fg^{-}\right)  -2\left(  fg^{-}\right)  =0.
\]
Once again the fact that $A$ is semiprime yields $g^{-}=0$, and so $g\geq0.$
Since $A$ is self-modulus modular in $A$ and $g=\left\vert g\right\vert ,$
there exists $h\in A$ such that $g=gh+h$. Finally, let $k=f+h-fh$. We have
\begin{align*}
f+k-fk  &  =2f+h-2fh-f^{2}+f^{2}h\\
&  =-\left(  f^{2}-2f\right)  +\left(  f^{2}-2f\right)  h+h\\
&  =-g+gh+h\\
&  =0.
\end{align*}
It follows that $f+k=fk.$ Therefore $f$ is quasi-invertible in $A.$ Thus $A$
is bounded quasi-inversion closed.
\end{proof}

\begin{theorem}
Let $A$ be an Archimedean almost $f$-algebra. Then $A$ is bounded
quasi-inversion closed if and only if $A$ is self-modulus modular in $A$.
\end{theorem}

\begin{proof}
$\left(  \Rightarrow\right)  $ Suppose that $A$ is bounded quasi-inversion
closed, and let $f\in A.$ Put $g=-\left\vert f\right\vert .$ Since $\left\vert
f\right\vert \geq0,$ we have $\left\vert f\right\vert ^{2}\geq0,$ and hence
\[
g^{2}-g=\left\vert f\right\vert ^{2}+\left\vert f\right\vert \geq\left\vert
f\right\vert =\left\vert g\right\vert \geq0.
\]
Thus $\left\vert g\right\vert \leq\left\vert g^{2}-g\right\vert .$ Since $A$
is bounded quasi-inversion closed, there exists $h\in A$ such that $g+h=gh,$
that is, $-\left\vert f\right\vert +h=-\left\vert f\right\vert h,$ or
equivalently $\left\vert f\right\vert =\left\vert f\right\vert h+h.$ Therefore
$A$ is self-modulus modular in $A.$

$\left(  \Leftarrow\right)  $ Assume that $A$ is self-modulus modular in $A.$
It is well-known that $B=A/N(A)$ is an Archimedean semiprime $f$-algebra. Let
$q:A\longrightarrow B$ be the canonical quotient map, which is a surjective
algebra and lattice homomorphism with $\ker(q)=N(A).$ By Proposition 1$(iv),$
$B=q(A)$ is self-modulus modular in $B,$ and therefore $B$ is bounded
quasi-inversion closed by Theorem 2. Now let $f\in A$ satisfy $\left\vert
f\right\vert \leq\left\vert f^{2}-f\right\vert .$ Passing to $B,$ we obtain
\[
\left\vert q(f)\right\vert \leq\left\vert q(f)^{2}-q(f)\right\vert .
\]
Consequently, $q(f)$ is quasi-invertible in $B,$ so there exists $k\in A$ such
that
\[
n:=f+k-fk\in\ker(q)=N(A).
\]
It is well known that
\begin{align*}
N(A)  &  =\{f\in A:f^{3}=0\}\\
&  =\{f\in A:f^{2}g=0\text{ for all }g\in A\}\\
&  =\{f\in A:fgh=0\text{ for all }g,h\in A\}
\end{align*}
(see \cite[Theorem 3.2]{4}). Let $p=n+n^{2}$ and let $k^{\prime}=k-p+kp.$
Hence $k^{\prime}=k-n-n^{2}+kn.$ Therefore
\begin{align*}
f+k^{\prime}-fk^{\prime}  &  =f+k-n-n^{2}+kn-f\left(  k-n-n^{2}+kn\right) \\
&  =f+k-n-n^{2}+kn-fk-fn\\
&  =\left(  f+k-fk\right)  -\left(  n+n^{2}\right)  +\left(  kn+fn\right) \\
&  =\left(  f+k-fk\right)  -\left(  n+n^{2}\right)  +\left(  f+k-fk\right)
\left(  n+n^{2}\right) \\
&  =n-\left(  n+n^{2}\right)  +n\left(  n+n^{2}\right) \\
&  =n-n-n^{2}+n^{2}\\
&  =0.
\end{align*}
Hence $f+k^{\prime}=fk^{\prime},$ so $f\in Q(A).$ Thus $A$ is bounded
quasi-inversion closed.
\end{proof}

Combining Proposition 3 and Theorem 2 immediately recovers \cite[Theorem 1]{5}.

\begin{corollary}
[\cite{5}, Theorem 1]Let $A$ be a unital $f$-algebra with multiplicative
identity $e.$ Then $A$ is bounded quasi-inversion closed in $A$ if and only if
$A$ is bounded inversion closed.
\end{corollary}

Similarly, combining Proposition 2 and Theorem 2 yields \cite[Theorem 2]{5}.

\begin{corollary}
[\cite{5}, Theorem 2]Let $A$ be an $(ru)$-complete semiprime $f$-algebra. Then
$A$ is bounded quasi-inversion closed in $A.$
\end{corollary}

In both \cite{5} and \cite{6}, the set of bounded elements of an Archimedean
$f$-algebra $A$ is defined by
\[
A^{\ast}=\{f\in A:f^{2}\leq\lambda\left\vert f\right\vert \text{ for some
}\lambda>0\}.
\]
To extend this notion to Archimedean almost $f$-algebras in a way that
coincides with $A^{\ast}$ in the $f$-algebra setting (see Remark 1 below), we
adopt the following cubic condition.

\begin{definition}
Let $A$ be an almost $f$-algebra. The set
\[
A_{b}=\left\{  f\in A:\left\vert f\right\vert ^{3}\leq\lambda f^{2}\text{ for
some }\lambda\in\mathbb{R}^{+}\right\}
\]
is called the set of all bounded elements of $A.$
\end{definition}

In \cite[Theorem 3]{5}, it was shown that when $A$ is an Archimedean semiprime
$f$-algebra, the set $A^{\ast}$ of bounded elements is simultaneously a
subalgebra and an order ideal of $A.$ Below, we prove that the corresponding
statement for $A_{b}$ holds in every Archimedean almost $f$-algebra, without
assuming semiprimeness. To this end, we first establish the following key
characterization via central orthomorphisms on the quotient $A/N_{2}(A).$

Let $A$ be an almost $f$-algebra and let $q:A\longrightarrow A/N_{2}(A)$ be
the canonical quotient map, which is a surjective algebra and lattice
homomorphism with $\ker(q)=N_{2}(A).$ We denote $q(f)$ by $\overline{f}$ for
all $f\in A.$

\begin{lemma}
Let $A$ be an almost $f$-algebra, and let $B=A/N_{2}(A).$ Then
\[
A_{b}=\{f\in A:\pi_{\left\vert \overline{f}\right\vert }\in Z(B)\}.
\]
\end{lemma}

\begin{proof}
$\left(  \subset\right)  $ Let $f\in A_{b}.$ Then there exists $\lambda
\in\mathbb{R}^{+}$ such that
\[
\left\vert f\right\vert ^{3}\leq\lambda f^{2}=\lambda\left\vert f\right\vert
^{2}.
\]
Passing to the quotient $B,$ we obtain $\left\vert \overline{f}\right\vert
^{3}\leq\lambda\left\vert \overline{f}\right\vert ^{2},$ that is,
\begin{equation}
\pi_{\left\vert \overline{f}\right\vert }\left(  \left\vert \overline
{f}\right\vert ^{2}\right)  \leq\lambda Id_{B}\left(  \left\vert \overline
{f}\right\vert ^{2}\right)  . \tag{4}
\end{equation}
Now let $\overline{h}\in\left\{  \left\vert \overline{f}\right\vert
^{2}\right\}  ^{d}$. Then $\left\vert \overline{h}\right\vert \wedge\left\vert
\overline{f}\right\vert ^{2}=0,$ which in the $f$-algebra $B$ implies
$\left\vert \overline{h}\right\vert \left\vert \overline{f}\right\vert ^{2}%
=0$. Hence
\[
\left(  \left\vert \overline{h}\right\vert \left\vert \overline{f}\right\vert
\right)  ^{2}=\left\vert \overline{h}\right\vert ^{2}\left\vert \overline
{f}\right\vert ^{2}=0,
\]
so $\left\vert \overline{h}\right\vert \left\vert \overline{f}\right\vert \in
N(B).$ On the other hand, $\left\vert \overline{h}\right\vert \left\vert
\overline{f}\right\vert \in N(B)^{d}$. Therefore
\[
\left\vert \overline{h}\right\vert \left\vert \overline{f}\right\vert \in
N(B)\cap N(B)^{d}=\{0\}.
\]
Thus $\left\vert \overline{h}\right\vert \left\vert \overline{f}\right\vert
=0,$ and hence
\begin{equation}
\pi_{\left\vert \overline{f}\right\vert }\left(  \left\vert \overline
{h}\right\vert \right)  =0\leq\lambda Id_{B}\left(  \left\vert \overline
{h}\right\vert \right)  . \tag{5}
\end{equation}
Consider the orthomorphism $T=\lambda Id_{B}-\pi_{\left\vert \overline
{f}\right\vert }\in\mathrm{Orth}(B).$ By $(4)$, $T\left(  \left\vert
\overline{f}\right\vert ^{2}\right)  \geq0$, so
\[
T^{-}\left(  \left\vert \overline{f}\right\vert ^{2}\right)  =\left(  T\left(
\left\vert \overline{f}\right\vert ^{2}\right)  \right)  ^{-}=0,
\]
whence $\left\vert \overline{f}\right\vert ^{2}\in\ker(T^{-}).$ Inasmuch as
$\ker(T^{-})$ is a band in $B$ (see \cite[Theorem 2.21]{3}), it follows that
\[
\left\{  \left\vert \overline{f}\right\vert ^{2}\right\}  ^{dd}\subset
\ker(T^{-}).
\]
Similarly, by $(5),$
\[
T\left(  \left\vert \overline{h}\right\vert \right)  \geq0\text{ for every
}\overline{h}\in\left\{  \left\vert \overline{f}\right\vert ^{2}\right\}
^{d}.
\]
Hence
\[
\left\vert T^{-}\left(  \overline{h}\right)  \right\vert =T^{-}\left(
\left\vert \overline{h}\right\vert \right)  =0.
\]
It follows that $T^{-}\left(  \overline{h}\right)  =0$ and so $\overline{h}%
\in\ker(T^{-}).$ Accordingly,
\[
\left\{  \left\vert \overline{f}\right\vert ^{2}\right\}  ^{d}\subset
\ker(T^{-}).
\]
Let $E=\left\{  \left\vert \overline{f}\right\vert ^{2}\right\}  ^{dd}%
\oplus\left\{  \left\vert \overline{f}\right\vert ^{2}\right\}  ^{d}.$
Obviously, $E$ is an order dense subset in $B.$ In view of \cite[Corollary 9.7
$(ii)$]{7}, we have $T^{-}=0.$ Thus
\[
0\leq\pi_{\left\vert \overline{f}\right\vert }\leq\lambda Id_{B},
\]
which shows that $\pi_{\left\vert \overline{f}\right\vert }\in Z(B).$

$\left(  \supset\right)  $ Suppose that $f\in A$ satisfies $\pi_{\left\vert
\overline{f}\right\vert }\in Z(B).$ Then there exists $\lambda\in
\mathbb{R}^{+}$ such that $0\leq\pi_{\left\vert \overline{f}\right\vert }%
\leq\lambda Id_{B}.$ It follows that
\[
0\leq\pi_{\left\vert \overline{f}\right\vert }\left(  \left\vert \overline
{f}\right\vert \right)  \leq\lambda Id_{B}\left(  \left\vert \overline
{f}\right\vert \right)  .
\]
Hence $\left\vert \overline{f}\right\vert ^{2}\leq\lambda\left\vert
\overline{f}\right\vert $ in $B,$ so there exists $n\in N_{2}(A)$ such that
\[
\left\vert f\right\vert ^{2}\leq\lambda\left\vert f\right\vert +n.
\]
As $n\left\vert f\right\vert =0$ (because $n\in N_{2}(A)$), we obtain
\[
\left\vert f\right\vert ^{3}\leq\lambda\left\vert f\right\vert ^{2}%
+n\left\vert f\right\vert =\lambda\left\vert f\right\vert ^{2}.
\]
Thus $f\in A_{b}.$
\end{proof}

With this description in hand, the algebraic and order structure of $A_{b}$
follows cleanly.

\begin{theorem}
Let $A$ be an almost $f$-algebra. Then $A_{b}$ is a subalgebra and an order
ideal of $A.$
\end{theorem}

\begin{proof}
Let $B=A/N_{2}(A).$ According to Lemma 1, $B$ is an Archimedean $f$-algebra.
It follows from Lemma 2 that
\[
A_{b}=\{f\in A:\pi_{\left\vert \overline{f}\right\vert }\in Z(B)\}.
\]
Recall that the center $Z(B)$ is both a subalgebra and an order ideal of
$\mathrm{Orth}(B).$ First we prove that $A_{b}$ is a vector subspace of $A.$
Let $f,g\in A_{b}$ and $\alpha\in\mathbb{R}$. Since
\[
0\leq\left\vert \overline{f+g}\right\vert \leq\left\vert \overline
{f}\right\vert +\left\vert \overline{g}\right\vert ,
\]
we have
\[
\pi_{\left\vert \overline{f+g}\right\vert }\leq\pi_{\left\vert \overline
{f}\right\vert }+\pi_{\left\vert \overline{g}\right\vert }\in Z(B),
\]
so $\pi_{\left\vert \overline{f+g}\right\vert }\in Z(B),$ and hence $f+g\in
A_{b}$. Likewise,
\[
\pi_{\left\vert \overline{\alpha f}\right\vert }=\left\vert \alpha\right\vert
\pi_{\left\vert \overline{f}\right\vert }\in Z(B),
\]
so $\alpha f\in A_{b}.$ Next we show that $A_{b}$ is closed under
multiplication. Let $f,g\in A_{b}$. Since $B$ is an $f$-algebra,
\[
\left\vert \overline{fg}\right\vert =\left\vert \overline{f}\overline
{g}\right\vert =\left\vert \overline{f}\right\vert \left\vert \overline
{g}\right\vert ,
\]
and therefore
\[
\pi_{\left\vert \overline{fg}\right\vert }=\pi_{\left\vert \overline
{f}\right\vert }\pi_{\left\vert \overline{g}\right\vert }\in Z(B).
\]
Thus $fg\in A_{b},$ so $A_{b}$ is a subalgebra of $A$. Finally, we prove that
$A_{b}$ is an order ideal of $A.$ Let $g\in A$ and $f\in A_{b}$ satisfy
$\left\vert g\right\vert \leq\left\vert f\right\vert $. Then
\[
0\leq\left\vert \overline{g}\right\vert \leq\left\vert \overline{f}\right\vert
,
\]
whence
\[
0\leq\pi_{\left\vert \overline{g}\right\vert }\leq\pi_{\left\vert \overline
{f}\right\vert }\in Z(B).
\]
Consequently, $\pi_{\left\vert \overline{g}\right\vert }\in Z(B),$ so $g\in
A_{b}.$ Therefore $A_{b}$ is simultaneously a subalgebra and an order ideal of
$A.$
\end{proof}

\begin{remark}
In any Archimedean $f$-algebra $A$ (not necessarily semiprime), Definition 3
coincides with the quadratic condition
\[
A^{\ast}=\{f\in A:f^{2}\leq\lambda\left\vert f\right\vert \text{ for some
}\lambda\in\mathbb{R}^{+}\}
\]
used in \cite{5}. Indeed, multiplying $f^{2}\leq\lambda\left\vert f\right\vert
$ by $\left\vert f\right\vert \geq0$ gives $\left\vert f\right\vert ^{3}%
\leq\lambda f^{2}$, so $A^{\ast}\subset A_{b}.$ Conversely, suppose that $f\in
A_{b},$ so that $\left\vert f\right\vert ^{3}\leq\lambda f^{2}$ for some
$\lambda\in\mathbb{R}^{+}$. Since $\pi_{\left\vert f\right\vert }%
\in\mathrm{Orth}(A)^{+}$ is a lattice homomorphism, we obtain
\[
\pi_{\left\vert f\right\vert }\left(  \left(  f^{2}-\lambda\left\vert
f\right\vert \right)  ^{+}\right)  =\left(  \pi_{\left\vert f\right\vert
}\left(  f^{2}-\lambda\left\vert f\right\vert \right)  \right)  ^{+}=\left(
\left\vert f\right\vert ^{3}-\lambda f^{2}\right)  ^{+}=0,
\]
and hence $\left(  f^{2}-\lambda\left\vert f\right\vert \right)  ^{+}\in
\ker\left(  \pi_{\left\vert f\right\vert }\right)  .$ On the other hand,
\[
0\leq\left(  f^{2}-\lambda\left\vert f\right\vert \right)  ^{+}\leq f^{2}%
=\pi_{\left\vert f\right\vert }\left(  \left\vert f\right\vert \right)  \in
\pi_{\left\vert f\right\vert }\left(  A\right)  \subset\left(  \ker\left(
\pi_{\left\vert f\right\vert }\right)  \right)  ^{d}.
\]
Consequently,
\[
\left(  f^{2}-\lambda\left\vert f\right\vert \right)  ^{+}\in\ker\left(
\pi_{\left\vert f\right\vert }\right)  \cap\left(  \ker\left(  \pi_{\left\vert
f\right\vert }\right)  \right)  ^{d}=\left\{  0\right\}  .
\]
Therefore $f^{2}\leq\lambda\left\vert f\right\vert $ and thus $A_{b}=A^{\ast
}.$ However, in the setting of Archimedean almost $f$-algebras, the similar
expression of $A^{\ast}$ need not be an order ideal, which is why the cubic
condition $\left\vert f\right\vert ^{3}\leq\lambda f^{2}$ of Definition 3 is
required for Theorem 4. Indeed, equip $A=\mathbb{R}^{2}$ with the
coordinatewise order and the multiplication
\[
(x_{1},x_{2})(y_{1},y_{2})=(0,x_{1}y_{1}).
\]
Then $A$ is an almost $f$-algebra (with $A^{3}=\{0\}$). Here $f=(1,1)$
satisfies $f^{2}=(0,1)\leq\left\vert f\right\vert ,$ so $f\in A^{\ast},$
whereas $g=(1,0)$ satisfies $0\leq g\leq f$ and $g^{2}=(0,1)\nleq
(\lambda,0)=\lambda\left\vert g\right\vert $ for every $\lambda\in
\mathbb{R}^{+}$, so $g\notin A^{\ast}.$ Moreover, $(1,1),(1,-1)\in A^{\ast}$
while $(1,1)+(1,-1)=(2,0)\notin A^{\ast},$ so $A^{\ast}$ is neither an order
ideal nor a vector subspace of $A$. By contrast, $\left\vert x\right\vert
^{3}=0$ for all $x\in A,$ so $A_{b}=A.$
\end{remark}

We can now define intermediate subalgebras in the general setting of almost
$f$-algebras.

\begin{definition}
Let $A$ be an almost $f$-algebra. A subalgebra $M$ of $A$ is said to be
intermediate in $A$ if $A_{b}\subset M$.
\end{definition}

The following lemma shows that in an $f$-algebra, the element $h$ witnessing
the modulus-modular relation $\left\vert f\right\vert =\left\vert f\right\vert
h+h$ is automatically positive, bounded by $\left\vert f\right\vert ,$ and
central in the sense that $0\leq\pi_{h}\leq Id_{A}.$

\begin{lemma}
\label{lem:h-bounds} Let $A$ be an $f$-algebra and let $f,h\in A$ satisfy
$\left\vert f\right\vert =\left\vert f\right\vert h+h.$ Then $0\leq
h\leq\left\vert f\right\vert $ and $0\leq\pi_{h}\leq Id_{A}$ (in particular,
$h\in A_{\left\vert f\right\vert }\cap A_{b}$).
\end{lemma}

\begin{proof}
Writing $h=h^{+}-h^{-},$ we have
\[
\left\vert f\right\vert =(\left\vert f\right\vert h^{+}+h^{+})-(\left\vert
f\right\vert h^{-}+h^{-}).
\]
Since $A$ is an $f$-algebra and $h^{+}\wedge h^{-}=0,$ we have
\[
(\left\vert f\right\vert h^{+})\wedge h^{-}=h^{+}\wedge(\left\vert
f\right\vert h^{-})=(\left\vert f\right\vert h^{+})\wedge(\left\vert
f\right\vert h^{-})=0,
\]
and hence
\[
(\left\vert f\right\vert h^{+}+h^{+})\wedge(\left\vert f\right\vert
h^{-}+h^{-})=0.
\]
Inasmuch as both terms are positive, it follows that
\[
\left\vert f\right\vert h^{-}+h^{-}=(\left\vert f\right\vert )^{-}=0.
\]
As $\left\vert f\right\vert h^{-}\geq0$ and $h^{-}\geq0,$ we obtain $h^{-}=0,$
so $h\geq0.$ Consequently,
\begin{equation}
0\leq h=\left\vert f\right\vert -\left\vert f\right\vert h\leq\left\vert
f\right\vert . \tag{6}
\end{equation}
Therefore $h\in A_{\left\vert f\right\vert }.$

Next, consider the orthomorphism $S=Id_{A}-\pi_{h}\in\mathrm{Orth}(A).$ Since
\[
S(\left\vert f\right\vert )=\left\vert f\right\vert -\left\vert f\right\vert
h=h\geq0,
\]
we have
\[
S^{-}(\left\vert f\right\vert )=(S(\left\vert f\right\vert ))^{-}=h^{-}=0.
\]
Accordingly, $\left\vert f\right\vert \in\ker(S^{-}).$ Given that $S^{-}$ is
an orthomorphism on $A$, by \cite[Theorem 2.21]{3} its kernel $\ker(S^{-})$ is
a band of $A,$ and therefore $\left\{  \left\vert f\right\vert \right\}
^{dd}\subset\ker(S^{-})$. On the other hand, let $k\in\left\{  \left\vert
f\right\vert \right\}  ^{d}$. Then $\left\vert k\right\vert \wedge\left\vert
f\right\vert =0$ in $A$ implies $\left\vert k\right\vert \left\vert
f\right\vert =0.$ Multiplying $(6)$ by $\left\vert k\right\vert \geq0$ gives
\[
0\leq\left\vert k\right\vert \left\vert h\right\vert \leq\left\vert
k\right\vert \left\vert f\right\vert =0.
\]
Hence $\left\vert k\right\vert \left\vert h\right\vert =0$. Thus
\[
S(\left\vert k\right\vert )=\left\vert k\right\vert -\left\vert k\right\vert
h=\left\vert k\right\vert \geq0,
\]
so $S^{-}(\left\vert k\right\vert )=(S(\left\vert k\right\vert ))^{-}=0$ and
$k\in\ker(S^{-}).$ Consequently,
\[
\left\{  \left\vert f\right\vert \right\}  ^{d}\subset\ker(S^{-}).
\]
Let $D=\left\{  \left\vert f\right\vert \right\}  ^{dd}\oplus\left\{
\left\vert f\right\vert \right\}  ^{d}.$ Clearly, $D^{d}=\{0\}.$ Moreover, as
$\ker(S^{-})$ is a band and $D\subset\ker(S^{-})$, one has
\[
\ker(S^{-})^{d}\subset D^{d}=\{0\}\implies\ker(S^{-})=\ker(S^{-})^{dd}=A.
\]
Therefore $S^{-}=0,$ hence $S\geq0,$ and thus
\[
0\leq\pi_{h}\leq Id_{A}.
\]
It follows that
\[
0\leq\pi_{h}\left(  \left\vert h\right\vert ^{2}\right)  \leq Id_{A}\left(
\left\vert h\right\vert ^{2}\right)  ,
\]
whence $\left\vert h\right\vert ^{3}\leq\left\vert h\right\vert ^{2}.$
Therefore $h\in A_{b},$ and thus $h\in A_{\left\vert f\right\vert }\cap
A_{b}.$
\end{proof}

Lemma 3 leads directly to several equivalent formulations of modulus
modularity for subalgebras of an $f$-algebra, as well as to the universal
minimality of $A_{b}$ and an operator-theoretic characterization in
$\mathrm{Orth}(A).$

\begin{theorem}
Let $A$ be an $f$-algebra and let $M$ be a subalgebra of $A$. Then the
following assertions are equivalent:\newline$(i)$ $M$ is $A$-modulus modular
in $A;$\newline$(ii)$ $M$ is $A_{b}$-modulus modular in $A;$\newline$(iii)$
$M$ is $A_{M}$-modulus modular in $A;$\newline$(iv)$ $M$ is $\left(  A_{M}\cap
A_{b}\right)  $-modulus modular in $A.$\newline If, in addition, $M$ is an
intermediate subalgebra of $A,$ then the above assertions are also equivalent
to:\newline$(v)$ $M$ is self-modulus modular in $A.$
\end{theorem}

\begin{proof}
Since $A_{M}\cap A_{b}\subset A_{b}\subset A$ and $A_{M}\cap A_{b}\subset
A_{M}\subset A,$ the implications $(iv)\Rightarrow(ii)\Rightarrow(i)$ and
$(iv)\Rightarrow(iii)\Rightarrow(i)$ are immediate.

$(i)\Rightarrow(iv)$ Let $f\in M.$ By $(i),$ there exists $h\in A$ such that
\[
\left\vert f\right\vert =\left\vert f\right\vert h+h.
\]
By applying Lemma 3, we obtain
\[
h\in A_{\left\vert f\right\vert }\cap A_{b}\subset A_{M}\cap A_{b}.
\]
Thus $M$ is $(A_{M}\cap A_{b})$-modulus modular in $A.$

Finally, suppose that $M$ is an intermediate subalgebra of $A$ ($A_{b}\subset
M\subset A$).

$(ii)\Rightarrow(v)$ For every $f\in M,$ there exists $h\in A_{b}$ such that
$\left\vert f\right\vert =\left\vert f\right\vert h+h.$ Since $A_{b}\subset
M,$ we have $h\in M,$ so $M$ is self-modulus modular in $A.$

$(v)\Rightarrow(i)$ Since $M\subset A,$ every self-modulus modular subalgebra
of $A$ is immediately $A$-modulus modular in $A.$
\end{proof}

\begin{theorem}
\label{thm:Ab-min} Let $A$ be an Archimedean $f$-algebra and let $I$ be an
order ideal of $A.$ Then $A$ is $I$-modulus modular in $A$ if and only if $A$
is self-modulus modular in $A$ and $A_{b}\subset I.$ In particular, whenever
$A$ is self-modulus modular in $A,$
\[
A_{b}=\bigcap\left\{  I\subset A:I\text{ is an order ideal of }A\text{ and
}A\text{ is }I\text{-modulus modular in }A\right\}  .
\]
\end{theorem}

\begin{proof}
$(\Leftarrow)$ If $A$ is self-modulus modular in $A,$ then $A$ is $A_{b}%
$-modulus modular in $A$ by Theorem 5. Since $A_{b}\subset I,$ it follows
immediately that $A$ is $I$-modulus modular in $A.$

$(\Rightarrow)$ Since $I\subset A,$ $A$ is clearly self-modulus modular in
$A.$ Let $f\in A_{b}.$ By Lemma 2, there exists $\lambda\in\mathbb{R}^{+}$
such that $0\leq\pi_{\left\vert \overline{f}\right\vert }\leq\lambda Id_{B}$
in $B=A/N(A),$ $\left(  \text{here }N(A)=N_{2}(A)\right)  .$ Because $A$ is
$I$-modulus modular in $A,$ there exists $h\in I$ such that $\left\vert
f\right\vert =\left\vert f\right\vert h+h,$ and $h\geq0$ by Lemma 3. Passing
to $B,$ we obtain
\[
\left\vert \overline{f}\right\vert \overline{h}=\pi_{\left\vert \overline
{f}\right\vert }\left(  \overline{h}\right)  \leq\lambda\overline{h}.
\]
Hence there exists $n\in N(A)$ such that $\left\vert f\right\vert h\leq\lambda
h+n.$ It follows that
\[
0\leq\left(  \left\vert f\right\vert h-\lambda h\right)  ^{+}\leq n^{+}\in
N(A),
\]
so $\left(  \left\vert f\right\vert h-\lambda h\right)  ^{+}\in N(A).$ On the
other hand,
\[
0\leq\left(  \left\vert f\right\vert h-\lambda h\right)  ^{+}\leq\left\vert
f\right\vert h=\pi_{\left\vert f\right\vert }(h)\in\pi_{\left\vert
f\right\vert }(A)\subset\left(  \ker\left(  \pi_{\left\vert f\right\vert
}\right)  \right)  ^{d}\subset N(A)^{d}.
\]
Therefore $\left(  \left\vert f\right\vert h-\lambda h\right)  ^{+}\in
N(A)\cap N(A)^{d}=\{0\},$ which yields $\left\vert f\right\vert h\leq\lambda
h.$ Consequently,
\[
0\leq\left\vert f\right\vert =\left\vert f\right\vert h+h\leq(\lambda+1)h\in
I.
\]
Since $I$ is an order ideal of $A,$ we conclude that $f\in I.$ Thus
$A_{b}\subset I.$ The intersection formula follows immediately.
\end{proof}

\begin{theorem}
Let $A$ be an Archimedean $f$-algebra. The following assertions are
equivalent:\newline$(i)$ $A$ is self-modulus modular in $A$ (equivalently,
bounded quasi-inversion closed);\newline$(ii)$ For every $f\in A,$ the
orthomorphism $Id_{A}+\pi_{\left\vert f\right\vert }$ is invertible in
$\mathrm{Orth}(A)$;\newline$(iii)$ For every $f\in A,$ the operator
$Id_{A}+\pi_{\left\vert f\right\vert }:A\longrightarrow A$ is
surjective;\newline$(iv)$ For every $f\in A,$ there exists $h\in A_{b}$ such
that $\left(  Id_{A}+\pi_{\left\vert f\right\vert }\right)  ^{-1}=Id_{A}%
-\pi_{h}$ in $\mathrm{Orth}(A).$
\end{theorem}

\begin{proof}
$(i)\Rightarrow(iv)$ Let $f\in A.$ Since $A$ is self-modulus modular in $A,$
there exists $h\in A$ such that $\left\vert f\right\vert =\left\vert
f\right\vert h+h.$ By Lemma 3, $h\in A_{b}$ and $0\leq\pi_{h}\leq Id_{A}.$ For
every $x\in A,$
\[
\left(  Id_{A}+\pi_{\left\vert f\right\vert }\right)  \left(  Id_{A}-\pi
_{h}\right)  (x)=x-xh+\left\vert f\right\vert x-\left\vert f\right\vert
hx=x+\left(  \left\vert f\right\vert -\left\vert f\right\vert h-h\right)
x=x,
\]
and similarly $\left(  Id_{A}-\pi_{h}\right)  \left(  Id_{A}+\pi_{\left\vert
f\right\vert }\right)  (x)=x.$ Hence $\left(  Id_{A}+\pi_{\left\vert
f\right\vert }\right)  ^{-1}=Id_{A}-\pi_{h}\in Z(A).$

$(iv)\Rightarrow(ii)\Rightarrow(iii)$ Immediate.

$(iii)\Rightarrow(i)$ For any $f\in A,$ surjectivity of $Id_{A}+\pi
_{\left\vert f\right\vert }$ yields $h\in A$ such that $\left(  Id_{A}%
+\pi_{\left\vert f\right\vert }\right)  (h)=\left\vert f\right\vert ,$ that
is, $\left\vert f\right\vert =\left\vert f\right\vert h+h.$
\end{proof}

We close this section by establishing a $1$-Lipschitz order inequality and
monotonicity property for the assignment $f\mapsto h,$ which in turn implies
that modulus modularity is stable under relative uniform closures.

\begin{proposition}
\label{prop:lipschitz} Let $A$ be an Archimedean $f$-algebra, and let
$f_{1},f_{2},h_{1},h_{2}\in A$ satisfy $\left\vert f_{1}\right\vert
=\left\vert f_{1}\right\vert h_{1}+h_{1}$ and $\left\vert f_{2}\right\vert
=\left\vert f_{2}\right\vert h_{2}+h_{2}.$ Then
\[
h_{1}-h_{2}=\left(  Id_{A}-\pi_{h_{1}}\right)  \left(  Id_{A}-\pi_{h_{2}%
}\right)  \left(  \left\vert f_{1}\right\vert -\left\vert f_{2}\right\vert
\right)  .
\]
In particular:\newline$(i)$ $\left\vert h_{1}-h_{2}\right\vert \leq\left\vert
\left\vert f_{1}\right\vert -\left\vert f_{2}\right\vert \right\vert
\leq\left\vert f_{1}-f_{2}\right\vert ;$\newline$(ii)$ If $0\leq f_{2}\leq
f_{1},$ then $0\leq h_{2}\leq h_{1}.$
\end{proposition}

\begin{proof}
Direct computation gives
\begin{align*}
\left(  Id_{A}+\pi_{\left\vert f_{1}\right\vert }\right)  \left(  h_{1}%
-h_{2}\right)   &  =\left(  h_{1}+\left\vert f_{1}\right\vert h_{1}\right)
-\left(  h_{2}+\left\vert f_{1}\right\vert h_{2}\right) \\
&  =\left\vert f_{1}\right\vert -\left(  \left\vert f_{2}\right\vert
-\left\vert f_{2}\right\vert h_{2}\right)  -\left\vert f_{1}\right\vert
h_{2}\\
&  =\left(  \left\vert f_{1}\right\vert -\left\vert f_{2}\right\vert \right)
-\left(  \left\vert f_{1}\right\vert -\left\vert f_{2}\right\vert \right)
h_{2}\\
&  =\left(  Id_{A}-\pi_{h_{2}}\right)  \left(  \left\vert f_{1}\right\vert
-\left\vert f_{2}\right\vert \right)  .
\end{align*}
Applying $\left(  Id_{A}+\pi_{\left\vert f_{1}\right\vert }\right)
^{-1}=Id_{A}-\pi_{h_{1}}$ to both sides yields the desired identity. By Lemma
3, $0\leq Id_{A}-\pi_{h_{i}}\leq Id_{A}$ for $i=1,2,$ so both operators are
positive orthomorphisms (and hence lattice homomorphisms). Taking moduli
yields $(i),$ and positivity yields $(ii).$
\end{proof}

\begin{theorem}
Let $A$ be a self-modulus modular Archimedean $f$-algebra, let $I$ be an order
ideal of $A,$ and let $M$ be an $I$-modulus modular subalgebra of $A.$ Then
the relative uniform closure $\overline{M}^{ru}$ is an $\overline{I}^{ru}%
$-modulus modular subalgebra of $A.$ In particular, if $M$ is self-modulus
modular in $A,$ then $\overline{M}^{ru}$ is a self-modulus modular subalgebra
(and hence a vector sublattice) of $A.$
\end{theorem}

\begin{proof}
In an Archimedean $f$-algebra, $\overline{M}^{ru}$ is a subalgebra of $A$ and
$\overline{I}^{ru}$ is an order ideal of $A.$ Let $\Phi:A\longrightarrow
A_{b}$ denote the map assigning to each $f\in A$ the unique element $h\in
A_{b}$ satisfying $\left\vert f\right\vert =\left\vert f\right\vert h+h,$ and
define
\[
E:=\left\{  f\in A:\Phi(f)\in\overline{I}^{ru}\right\}  .
\]
If $(f_{n})_{n\in\mathbb{N}}\subset E$ satisfies $f_{n}\longrightarrow f$
$(u)$ for some $u\in A^{+},$ then Proposition 4 yields
\[
\left\vert \Phi(f_{n})-\Phi(f)\right\vert \leq\left\vert f_{n}-f\right\vert
\longrightarrow0\quad(u),
\]
so $\Phi(f)\in\overline{I}^{ru}$ and hence $f\in E.$ Therefore $E$ is
$(ru)$-closed. Since $M\subset E,$ it follows that $\overline{M}^{ru}\subset
E,$ which means that $\overline{M}^{ru}$ is $\overline{I}^{ru}$-modulus
modular in $A.$ The self-modulus modular assertion follows by replacing
$\overline{I}^{ru}$ with $\overline{M}^{ru}$ in the definition of $E$ and
applying Theorem 1.
\end{proof}

\section{Order-Ideal Structure and Rings of Fractions for $I$-Intermediate
Subalgebras}

A subalgebra containing an arbitrary order ideal $I$ of an Archimedean almost
$f$-algebra $A$ need not be an order ideal, or even a vector sublattice. Once
$I$-modulus modularity is imposed, however, the picture changes completely. In
this section we show that every $I$-intermediate, $I$-modulus modular
subalgebra of an Archimedean $f$-algebra is automatically an order ideal and
admits a unit-free representation as a ring of orthomorphism fractions.
Extending these ideas to general Archimedean almost $f$-algebras, we prove
that the order-ideal property persists whenever $N_{2}(A)\subset M,$ and
sharpen this to the exact criterion $A_{M}\cap N_{2}(A)\subset M.$

\begin{definition}
Let $A$ be an almost $f$-algebra, and let $I$ be an order ideal of $A.$ A
subalgebra $M$ of $A$ is said to be $I$-intermediate in $A$ whenever $I\subset
M.$
\end{definition}

\begin{example}
Let $A=\mathbb{R}^{\mathbb{N}}$ be the $f$-algebra of all real sequences under
pointwise operations, and let $I=c_{00}$ be the order ideal of finitely
supported sequences. Both $M_{1}=c_{0}$ (sequences converging to $0$) and
$M_{2}=c$ (convergent sequences) are subalgebras of $\mathbb{R}^{\mathbb{N}}$
containing $c_{00},$ so both are $c_{00}$-intermediate in $\mathbb{R}%
^{\mathbb{N}}$.
\end{example}

Two simple observations show that $I$-intermediate, $I$-modulus modular
subalgebras are automatically self-modulus modular and therefore vector sublattices.

\begin{lemma}
\label{lem:inter-self} Let $A$ be an almost $f$-algebra, let $I$ be an order
ideal of $A,$ and let $M$ be a subalgebra of $A$. If $M$ is $I$-modulus
modular in $A$ and $I$-intermediate, then $M$ is self-modulus modular in $A.$
\end{lemma}

\begin{proof}
Let $f\in M.$ Since $M$ is $I$-modulus modular in $A$, there exists $h\in I$
such that $\left\vert f\right\vert =\left\vert f\right\vert h+h$. As $M$ is
$I$-intermediate, we have $h\in I\subset M$. Therefore $M$ is self-modulus
modular in $A.$
\end{proof}

\begin{lemma}
Let $A$ be an almost $f$-algebra, let $I$ be an order ideal of $A$, and let
$M$ be an $I$-modulus modular subalgebra of $A$. If $M$ is $I$-intermediate,
then $g^{+},g^{-}\in M$ and $\left\vert g\right\vert \in M$ for every $g\in
M.$
\end{lemma}

\begin{proof}
Let $g\in M$. Since $M$ is $I$-modulus modular in $A$, there exists $h\in I$
such that $\left\vert g\right\vert =\left\vert g\right\vert h+h$. In addition,
as $M$ is $I$-intermediate, it follows from Lemma 4 that $M$ is self-modulus
modular in $A$. By Theorem 1, $M$ is a vector sublattice of $A$, whence
$g^{+},g^{-}\in M$ and $\left\vert g\right\vert \in M$ for every $g\in M.$
\end{proof}

We can now establish the order-ideal property and ring-of-fractions
representation for $I$-intermediate, $I$-modulus modular subalgebras in
Archimedean $f$-algebras.

\begin{theorem}
\label{thm:ideal-f} Let $A$ be an $f$-algebra, let $I$ be an order ideal of
$A,$ and let $M$ be an $I$-modulus modular subalgebra of $A.$ If $M$ is
$I$-intermediate, then $M$ is an order ideal of $A.$
\end{theorem}

\begin{proof}
Let $f\in A$ and $g\in M$ be such that $\left\vert f\right\vert \leq\left\vert
g\right\vert $. To show that $M$ is an order ideal of $A,$ we must show that
$f\in M.$ Since $M$ is $I$-modulus modular in $A,$ there exists $h\in I$ such
that $\left\vert g\right\vert =\left\vert g\right\vert h+h$. Since $M$ is an
$I$-intermediate subalgebra which is self-modulus modular in $A,$ it follows
from Lemma 5 that $\left\vert g\right\vert \in M.$ Moreover, by Lemma 3, we
have $0\leq\pi_{h}\leq Id_{A},$ so $Id_{A}-\pi_{h}$ is a positive
orthomorphism on $A$ (and in particular a lattice homomorphism). Therefore
\begin{align*}
\left\vert f-fh\right\vert  &  =\left\vert \left(  Id_{A}-\pi_{h}\right)
\left(  f\right)  \right\vert \\
&  =\left(  Id_{A}-\pi_{h}\right)  \left(  \left\vert f\right\vert \right) \\
&  \leq\left(  Id_{A}-\pi_{h}\right)  \left(  \left\vert g\right\vert \right)
\\
&  =\left\vert g\right\vert -\left\vert g\right\vert h\\
&  =h\in I.
\end{align*}
Since $I$ is an order ideal of $A,$ it follows that $f-fh\in I.$ As $I\subset
M,$ we obtain $f-fh\in M.$ Furthermore, since $\left\vert g\right\vert \in M$
and $M$ is a subalgebra of $A,$ we have $\left\vert g\right\vert (f-fh)\in M.$
Finally, one has
\begin{align*}
f  &  =(f-fh)+fh\\
&  =(f-fh)+f(\left\vert g\right\vert -\left\vert g\right\vert h)\\
&  =(f-fh)+\left\vert g\right\vert (f-fh)\in M.
\end{align*}
Consequently, $M$ is an order ideal of $A.$
\end{proof}

As an immediate consequence, we obtain a direct proof of \cite[Theorem 4]{5}.

\begin{corollary}
[\cite{5}, Theorem 4]Let $A$ be a semiprime $f$-algebra which is bounded
quasi-inversion closed, and let $M$ be a subalgebra of $A.$ If $M$ is
intermediate, then $M$ is an order ideal of $A.$
\end{corollary}

\begin{proof}
Since $A$ is a semiprime $f$-algebra which is bounded quasi-inversion closed,
it follows from Theorem 2 that $A$ is self-modulus modular in $A.$ In
particular, for every $f\in M\subset A$, there exists $h\in A$ such that
$\left\vert f\right\vert =\left\vert f\right\vert h+h.$ Hence $M$ is
$A$-modulus modular in $A.$ By Theorem 5, $M$ is therefore $A_{b}$-modulus
modular in $A$. Moreover, $A_{b}$ is an order ideal of $A$ by Theorem 4, and
$M$ is $A_{b}$-intermediate by hypothesis. Applying Theorem 9 with $I=A_{b},$
we conclude that $M$ is an order ideal of $A.$
\end{proof}

\begin{remark}
By Theorem 5, if $M$ is $I$-modulus modular, it is automatically $(I\cap
A_{b})$-modulus modular. Consequently, Theorem 9 still holds under the
slightly weaker hypothesis $I\cap A_{b}\subset M$ (rather than $I\subset M$),
simply by applying Theorem 9 to the order ideal $I\cap A_{b}.$
\end{remark}

\begin{theorem}
Let $A$ be an Archimedean $f$-algebra, let $I$ be an order ideal of $A,$ and
let $M$ be an $I$-intermediate, $I$-modulus modular subalgebra of $A.$ Define
\[
U_{b}(I,M):=\left\{  h\in I\cap A_{b}:\text{there exists }m\in M\text{ such
that }m=mh+h\right\}  ,
\]
and $\mathcal{S}:=\left\{  Id_{A}-\pi_{h}:h\in U_{b}(I,M)\right\}  \subset
Z(A).$ Then:\newline$(i)$ $\mathcal{S}$ is a multiplicative subset of $Z(A)$
containing $Id_{A},$ and every $s\in\mathcal{S}$ is invertible in
$\mathrm{Orth}(A)$;\newline$(ii)$ $M$ coincides with the space of
orthomorphism fractions of $I\cap A_{b}$ with denominators in $\mathcal{S}:$
\[
M=\mathcal{S}^{-1}\left(  I\cap A_{b}\right)  :=\left\{  s^{-1}(k):k\in I\cap
A_{b},\;s\in\mathcal{S}\right\}  .
\]
\end{theorem}

\begin{proof}
First, observe that $I\cap A_{b}$ is a subalgebra of $A:$ if $h_{1},h_{2}\in
I\cap A_{b},$ then Lemma 2 gives $\lambda\in\mathbb{R}^{+}$ such that
$0\leq\pi_{\left\vert \overline{h_{2}}\right\vert }\leq\lambda Id_{B}$ in
$B=A/N_{2}(A),$ so $\left\vert h_{2}\right\vert \left\vert h_{1}\right\vert
\leq\lambda\left\vert h_{1}\right\vert +n$ for some $n\in N_{2}(A).$ Just as
in Remark 1, $\left(  \left\vert h_{2}\right\vert \left\vert h_{1}\right\vert
-\lambda\left\vert h_{1}\right\vert \right)  ^{+}\in N_{2}(A)\cap N_{2}%
(A)^{d}=\{0\},$ whence $\left\vert h_{1}h_{2}\right\vert \leq\lambda\left\vert
h_{1}\right\vert \in I.$ Thus $h_{1}h_{2}\in I,$ and $h_{1}h_{2}\in A_{b}$ by
Theorem 4.

$(i)$ Clearly $0\in U_{b}(I,M)$ (with $m=0$), so $Id_{A}\in\mathcal{S}.$ If
$h_{1},h_{2}\in U_{b}(I,M)$ with $m_{1},m_{2}\in M$ satisfying $m_{i}%
=m_{i}h_{i}+h_{i}$ ($i=1,2$), set $h=h_{1}+h_{2}-h_{1}h_{2}\in I\cap A_{b}$
and $m=m_{1}+m_{2}+m_{1}m_{2}\in M.$ A direct verification yields $m=mh+h,$ so
$h\in U_{b}(I,M)$ and
\[
\left(  Id_{A}-\pi_{h_{1}}\right)  \left(  Id_{A}-\pi_{h_{2}}\right)
=Id_{A}-\pi_{h}\in\mathcal{S}.
\]
Moreover, for any $h\in U_{b}(I,M)$ with $m=mh+h,$ one has $\left(  Id_{A}%
-\pi_{h}\right)  ^{-1}=Id_{A}+\pi_{m}\in\mathrm{Orth}(A).$

$(ii)$ If $s=Id_{A}-\pi_{h}\in\mathcal{S}$ (with $m=mh+h,$ $m\in M$) and $k\in
I\cap A_{b},$ then $s^{-1}(k)=k+mk\in M$ because $k\in I\subset M$ and $M$ is
a subalgebra. Conversely, let $f\in M.$ Since $M$ is $I$-modulus modular in
$A,$ there exists $h\in I$ such that $\left\vert f\right\vert =\left\vert
f\right\vert h+h.$ By Lemma 3, $h\in I\cap A_{b}$ and $0\leq\pi_{h}\leq
Id_{A};$ by Lemma 5, $\left\vert f\right\vert \in M,$ so $h\in U_{b}(I,M)$ and
$s:=Id_{A}-\pi_{h}\in\mathcal{S}.$ Setting $k:=s(f)=f-fh,$ the positive
orthomorphism $s$ satisfies
\[
\left\vert k\right\vert =\left\vert s(f)\right\vert =s\left(  \left\vert
f\right\vert \right)  =\left\vert f\right\vert -\left\vert f\right\vert h=h\in
I\cap A_{b}.
\]
Since $I\cap A_{b}$ is an order ideal of $A,$ we obtain $k\in I\cap A_{b},$
and therefore $f=s^{-1}(k)\in\mathcal{S}^{-1}\left(  I\cap A_{b}\right)  .$
\end{proof}

\begin{remark}
Theorem 10 extends the ring-of-fractions characterization of intermediate
algebras established for $C(X)$ in \cite{8} and for commutative unital
$f$-algebras with bounded inversion in \cite[Proposition 4]{9} to arbitrary
Archimedean $f$-algebras (without assuming a multiplicative unit or
semiprimeness) and arbitrary order ideals $I.$ Specifically, if $A$ is an
Archimedean unital $f$-algebra with bounded inversion (hence self-modulus
modular by Proposition 3) and $I=A_{b},$ then for any intermediate subalgebra
$M$ ($A_{b}\subset M\subset A$), the relation $m=mh+h$ ($h\in A_{b},$ $m\in
M$) is equivalent to $(e+m)(e-h)=e,$ so $u:=e-h$ belongs to $U(M)\cap A_{b}$
with $0\leq u\leq e$ and $u^{-1}=e+m\in M.$ Under the canonical identification
$a\longmapsto\pi_{a},$ $\mathcal{S}$ corresponds to the positive contractions
in the saturated multiplicative set $S_{M}:=U(M)\cap A_{b}$ of
\cite[Propositions 4 and 5]{9}, and Theorem 10 recovers $M=S_{M}^{-1}A_{b}.$
\end{remark}

We now turn to general Archimedean almost $f$-algebras, where square-zero
elements in $N_{2}(A)$ must be taken into account.

\begin{theorem}
Let $A$ be an almost $f$-algebra, let $I$ be an order ideal of $A,$ and let
$M$ be an $I$-modulus modular and $I$-intermediate subalgebra in $A.$ If
$N_{2}(A)\subset M$ (equivalently $I+N_{2}(A)\subset M$), then $M$ is an order
ideal of $A.$
\end{theorem}

\begin{proof}
Consider the $f$-algebra $B=A/N_{2}(A)$. Let
\[
\begin{array}
[c]{cccc}
q: & A & \longrightarrow & B\\
& f & \mapsto & \overline{f}
\end{array}
\]
be the canonical quotient map. Since $q$ is a surjective algebra and lattice
homomorphism, $[M]=q(M)$ is a subalgebra of $B,$ $[I]=q(I)$ is an order ideal
of $B,$ and $[I]\subset[M].$ Moreover, for any $\overline{g}\in[M]$ with $g\in
M$, since $M$ is $I$-modulus modular in $A,$ there exists $h\in I$ such that
$\left\vert g\right\vert =\left\vert g\right\vert h+h$. Accordingly,
\[
\left\vert \overline{g}\right\vert =\left\vert \overline{g}\right\vert
\overline{h}+\overline{h},\text{ with }\overline{h}\in[I].
\]
Thus $[M]$ is an $[I]$-modulus modular and $[I]$-intermediate subalgebra of
$B.$ By Theorem 9, $[M]$ is an order ideal of $B.$ Now let $f\in A$ and $g\in
M$ be such that $\left\vert f\right\vert \leq\left\vert g\right\vert $.
Passing to the quotient $B,$ we have $\left\vert \overline{f}\right\vert
\leq\left\vert \overline{g}\right\vert $ with $\overline{g}\in[M].$ Since
$[M]$ is an order ideal of $B,$ it follows that $\overline{f}\in[M].$ Hence
there exist $f_{0}\in M$ and $n\in N_{2}(A)$ such that $f=f_{0}+n.$ Inasmuch
as $f_{0}\in M$ and $n\in N_{2}(A)\subset M$, we conclude that $f\in M.$
Therefore $M$ is an order ideal of $A.$
\end{proof}

Since $N_{2}(A)$ is always contained in $A_{b},$ the classical intermediate
case ($A_{b}\subset M\subset A$) follows immediately.

\begin{corollary}
Let $A$ be an almost $f$-algebra, and let $M$ be an $A_{b}$-modulus modular
subalgebra of $A.$ If $M$ is an intermediate subalgebra of $A$ (i.e.,
$A_{b}\subset M\subset A$), then $M$ is an order ideal of $A.$
\end{corollary}

\begin{proof}
By Theorem 4, $A_{b}$ is an order ideal of $A.$ For every $f\in N_{2}(A),$ we
have $\left\vert f\right\vert ^{2}=f^{2}=0,$ and hence
\[
\left\vert f\right\vert ^{3}=0\leq\lambda f^{2}\text{ for any }\lambda
\in\mathbb{R}^{+}.
\]
Thus $N_{2}(A)\subset A_{b}\subset M.$ Applying Theorem 11 with $I=A_{b},$ we
conclude that $M$ is an order ideal of $A.$
\end{proof}

\begin{theorem}
\label{thm:almost-ideal-self} Let $A$ be a self-modulus modular Archimedean
almost $f$-algebra, and let $M$ be a subalgebra of $A$ which is also an order
ideal of $A.$ Then $M$ is self-modulus modular in $A$ (and hence bounded
quasi-inversion closed).
\end{theorem}

\begin{proof}
Let $f\in M.$ Since $A$ is self-modulus modular in $A,$ there exists $h\in A$
such that $\left\vert f\right\vert =\left\vert f\right\vert h+h.$ Passing to
the Archimedean $f$-algebra $B=A/N_{2}(A),$ we have $\left\vert \overline
{f}\right\vert =\left\vert \overline{f}\right\vert \overline{h}+\overline{h},$
so Lemma 3 yields $0\leq\overline{h}\leq\left\vert \overline{f}\right\vert $
in $B.$ Consequently,
\[
h^{-}\in N_{2}(A)=\mathrm{Ann}(A)\quad\text{and}\quad\left(  h-\left\vert
f\right\vert \right)  ^{+}\in N_{2}(A)=\mathrm{Ann}(A).
\]
It follows that $\left\vert f\right\vert h^{-}=0$ and $\left\vert f\right\vert
\left(  h-\left\vert f\right\vert \right)  ^{+}=0.$ Since $0\leq h^{+}%
\leq\left\vert f\right\vert +\left(  h-\left\vert f\right\vert \right)  ^{+},$
multiplying by $\left\vert f\right\vert \geq0$ gives
\[
0\leq\left\vert f\right\vert h=\left\vert f\right\vert h^{+}-\left\vert
f\right\vert h^{-}=\left\vert f\right\vert h^{+}\leq\left\vert f\right\vert
^{2}+\left\vert f\right\vert \left(  h-\left\vert f\right\vert \right)
^{+}=f^{2}.
\]
Because $M$ is a subalgebra of $A,$ we have $f^{2}\in M;$ because $M$ is an
order ideal of $A,$ it follows that $\left\vert f\right\vert \in M$ and
$\left\vert f\right\vert h\in M.$ Therefore
\[
h=\left\vert f\right\vert -\left\vert f\right\vert h\in M.
\]
Hence $M$ is self-modulus modular in $A,$ and thus bounded quasi-inversion closed.
\end{proof}

\begin{corollary}
Let $A$ be a self-modulus modular Archimedean almost $f$-algebra, and let $M$
be an $A_{b}$-modulus modular intermediate subalgebra of $A$ ($A_{b}\subset
M\subset A$). Then $M$ is an order ideal of $A$ and is itself bounded
quasi-inversion closed.
\end{corollary}

\begin{proof}
By Corollary 4, $M$ is an order ideal of $A.$ Applying Theorem 12 yields that
$M$ is self-modulus modular in $A,$ and hence bounded quasi-inversion closed.
\end{proof}

\begin{theorem}
Let $A$ be an Archimedean almost $f$-algebra, let $I$ be an order ideal of
$A,$ and let $M$ be an $I$-modulus modular and $I$-intermediate subalgebra of
$A.$ Then $M$ is an order ideal of $A$ if and only if $A_{M}\cap
N_{2}(A)\subset M,$ where $A_{M}$ denotes the order ideal generated by $M$ in
$A.$
\end{theorem}

\begin{proof}
$(\Rightarrow)$ If $M$ is an order ideal of $A,$ then $A_{M}=M,$ so $A_{M}\cap
N_{2}(A)\subset M.$

$(\Leftarrow)$ Let $f\in A$ and $g\in M$ satisfy $\left\vert f\right\vert
\leq\left\vert g\right\vert .$ Passing to the Archimedean $f$-algebra
$B=A/N_{2}(A)$ as in the proof of Theorem 11, we obtain $\overline{f}\in[M].$
Hence $f=f_{0}+n$ for some $f_{0}\in M$ and $n\in N_{2}(A).$ Then
\[
\left\vert n\right\vert =\left\vert f-f_{0}\right\vert \leq\left\vert
f\right\vert +\left\vert f_{0}\right\vert \leq\left\vert g\right\vert
+\left\vert f_{0}\right\vert \in M,
\]
so $n\in A_{M}\cap N_{2}(A)\subset M.$ Therefore $f=f_{0}+n\in M,$ and thus
$M$ is an order ideal of $A.$
\end{proof}

\begin{example}
The hypothesis $N_{2}(A)\subset M$ (or $A_{M}\cap N_{2}(A)\subset M$) cannot
be omitted in Archimedean almost $f$-algebras. Indeed, let $A=C(\mathbb{R}%
)\times C(\mathbb{R})$ equipped with the coordinatewise order and the
multiplication
\[
(f_{1},f_{2})(g_{1},g_{2})=(f_{1}g_{1},f_{1}g_{1}).
\]
Then $A$ is an Archimedean almost $f$-algebra (not an $f$-algebra) with
$N_{2}(A)=\{0\}\times C(\mathbb{R}).$ Let $I=C_{b}(\mathbb{R})\times
C_{b}(\mathbb{R}),$ which is an order ideal of $A,$ and define
\[
M=\left\{  (f_{1},f_{2})\in A:f_{2}-f_{1}\in C_{b}(\mathbb{R})\right\}  .
\]
Clearly, $M$ is an $I$-intermediate subalgebra of $A.$ Moreover, $M$ is
$I$-modulus modular in $A:$ for any $f=(f_{1},f_{2})\in M,$ define
\[
h_{1}=\frac{\left\vert f_{1}\right\vert }{\left\vert f_{1}\right\vert +1}\in
C_{b}(\mathbb{R})\quad\text{and}\quad h_{2}=\left(  \left\vert f_{2}%
\right\vert -\left\vert f_{1}\right\vert \right)  +h_{1}.
\]
Since $\left\vert \left\vert f_{2}\right\vert -\left\vert f_{1}\right\vert
\right\vert \leq\left\vert f_{2}-f_{1}\right\vert \in C_{b}(\mathbb{R}),$ we
have $h_{2}\in C_{b}(\mathbb{R}),$ so $h=(h_{1},h_{2})\in I$ and
\begin{align*}
\left\vert f\right\vert h+h
  &= \bigl(\left\vert f_{1}\right\vert h_{1}+h_{1},\;
     \left\vert f_{1}\right\vert h_{1}+h_{2}\bigr) \\
  &= \bigl(\left\vert f_{1}\right\vert,\;
     (\left\vert f_{1}\right\vert -h_{1})
     +(\left\vert f_{2}\right\vert -\left\vert f_{1}\right\vert +h_{1})\bigr) \\
  &= \left\vert f\right\vert.
\end{align*}
However, $M$ is not an order ideal of $A:$ taking $g(x)=(x^{2},x^{2})\in M$
and $f(x)=(0,x^{2})\in N_{2}(A),$ we have $0\leq f\leq g,$ while $f\notin M$
because $x^{2}\notin C_{b}(\mathbb{R}).$
\end{example}

\section{Applications to $\mathrm{Orth}(E)$ and Universal Completions}

Two canonical objects in vector lattice theory, the orthomorphism algebra
$\mathrm{Orth}(E)$ and the universal completion $E^{u}$ of an Archimedean
vector lattice $E$, provide natural testing grounds for our unit-free
framework. For both algebras, the preceding theorems yield order-ideal,
bounded quasi-inversion, ring-of-fractions, and $(ru)$-closure descriptions
covering localized (non-unital) as well as classical intermediate subalgebras.

\subsection{Localized and Intermediate Subalgebras of $\mathrm{Orth}(E)$}

Let $E$ be an $(ru)$-complete Archimedean vector lattice. By \cite[Theorems
9.4 and 9.5]{7}, $\mathrm{Orth}(E)$ is an $(ru)$-complete unital $f$-algebra
with multiplicative identity $Id_{E},$ and its ideal of bounded elements
coincides with the center $Z(E)=\mathrm{Orth}(E)_{b}.$ Our theory yields a
complete order-ideal, inversion, localization, and $(ru)$-closure description
of subalgebras of $\mathrm{Orth}(E),$ both with and without the identity
operator $Id_{E}.$

\begin{theorem}
Let $E$ be an $(ru)$-complete Archimedean vector lattice, let $\mathcal{I}$ be
an order ideal of $\mathrm{Orth}(E),$ and let $\mathcal{M}$ be a subalgebra of
$\mathrm{Orth}(E)$ such that $\mathcal{I}\cap Z(E)\subset\mathcal{M}%
\subset\mathcal{I}.$ Then:\newline$(i)$ $\mathcal{M}$ is an order ideal of
$\mathrm{Orth}(E)$;\newline$(ii)$ $\mathcal{M}$ is self-modulus modular in
$\mathrm{Orth}(E)$ and bounded quasi-inversion closed;\newline$(iii)$
$\mathcal{M}$ is a ring of orthomorphism fractions of $\mathcal{I}\cap Z(E),$
namely $\mathcal{M}=\mathcal{S}^{-1}(\mathcal{I}\cap Z(E))$ where
$\mathcal{S}=\{Id_{\mathrm{Orth}(E)}-\pi_{H}:H\in U_{b}(\mathcal{I}\cap
Z(E),\mathcal{M})\}$;\newline$(iv)$ The relative uniform closure
$\overline{\mathcal{M}}^{ru}$ in $\mathrm{Orth}(E)$ is an $(ru)$-closed order
ideal of $\mathrm{Orth}(E)$ and is bounded quasi-inversion closed.
\end{theorem}

\begin{proof}
Since $\mathrm{Orth}(E)$ is an $(ru)$-complete $f$-algebra, it is self-modulus
modular in $\mathrm{Orth}(E)$ by Proposition 2. Let $T\in\mathcal{M}.$ Then
there exists $H\in\mathrm{Orth}(E)$ such that $\left\vert T\right\vert
=\left\vert T\right\vert H+H.$ By Lemma 3, $0\leq H\leq\left\vert T\right\vert
$ and $H\in\mathrm{Orth}(E)_{b}=Z(E).$ Since $\mathcal{M}\subset\mathcal{I}$
and $\mathcal{I}$ is an order ideal of $\mathrm{Orth}(E),$ we obtain
$H\in\mathcal{I}\cap Z(E).$ Hence $\mathcal{M}$ is $(\mathcal{I}\cap
Z(E))$-modulus modular and $(\mathcal{I}\cap Z(E))$-intermediate in
$\mathrm{Orth}(E).$

Assertion $(i)$ now follows directly from Theorem 9 applied to the order ideal
$\mathcal{I}\cap Z(E).$ Assertion $(ii)$ follows from Theorem 12 and Theorem
3. Assertion $(iii)$ is an immediate consequence of Theorem 10. Finally, by
Theorem 8, $\overline{\mathcal{M}}^{ru}$ is an $\overline{\mathcal{I}\cap
Z(E)}^{ru}$-modulus modular subalgebra of $\mathrm{Orth}(E);$ since
$\mathcal{I}\cap Z(E)\subset\mathcal{M}$ implies $\overline{\mathcal{I}\cap
Z(E)}^{ru}\subset\overline{\mathcal{M}}^{ru},$ Theorems 9 and 12 yield $(iv).$
\end{proof}

Taking $\mathcal{I}=\mathrm{Orth}(E)$ in the preceding theorem yields the
following strong characterization of all subalgebras of $\mathrm{Orth}(E)$
containing the center $Z(E).$

\begin{corollary}
Let $E$ be an $(ru)$-complete Archimedean vector lattice, and let
$\mathcal{M}$ be any subalgebra of $\mathrm{Orth}(E)$ such that $Z(E)\subset
\mathcal{M}\subset\mathrm{Orth}(E).$ Then $\mathcal{M}$ is an order ideal of
$\mathrm{Orth}(E),$ is bounded inversion closed, coincides with a ring of
orthomorphism fractions of $Z(E),$ and its relative uniform closure
$\overline{\mathcal{M}}^{ru}$ in $\mathrm{Orth}(E)$ is an $(ru)$-closed,
bounded inversion closed order ideal of $\mathrm{Orth}(E).$
\end{corollary}

\begin{proof}
This follows immediately from Theorem 14 with $\mathcal{I}=\mathrm{Orth}(E)$
together with Proposition 3, since $Id_{E}\in Z(E)\subset\mathcal{M}%
\subset\overline{\mathcal{M}}^{ru}.$
\end{proof}

As a concrete non-unital specialization, if $B$ is any band in an
$(ru)$-complete vector lattice $E,$ then $\mathcal{I}_{B}=\{T\in
\mathrm{Orth}(E):T(B^{d})=\{0\}\}$ is a band (hence an order ideal) of
$\mathrm{Orth}(E),$ and every subalgebra $\mathcal{M}$ of $\mathrm{Orth}(E)$
satisfying $\mathcal{I}_{B}\cap Z(E)\subset\mathcal{M}\subset\mathcal{I}_{B}$
is automatically an order ideal of $\mathrm{Orth}(E)$ and bounded
quasi-inversion closed.

\subsection{Localized and Intermediate Subalgebras of the Universal Completion
$E^{u}$}

Recall that every Archimedean vector lattice $E$ admits a universal completion
$E^{u},$ which is a universally complete (hence Dedekind complete and
$(ru)$-complete) vector lattice containing $E$ as an order-dense vector
sublattice (see \cite[Theorem 7.21]{3}). Fixing a weak order unit $e\in
(E^{u})^{+}$ as multiplicative identity equips $E^{u}$ with a unique
$f$-algebra multiplication whose ideal of bounded elements is the principal
order ideal $(E^{u})_{e}.$

\begin{theorem}
Let $E$ be an Archimedean vector lattice with universal completion $E^{u}$ and
weak order unit $e\in(E^{u})^{+}$ as multiplicative identity. Let $I$ be any
order ideal of $E^{u}$ (not necessarily containing $e$), and let $M$ be a
subalgebra of $E^{u}$ satisfying $I\cap(E^{u})_{e}\subset M\subset I.$
Then:\newline$(i)$ $M$ is an order ideal of $E^{u}$;\newline$(ii)$ $M$ is
bounded quasi-inversion closed (and bounded inversion closed whenever $e\in
M$);\newline$(iii)$ $M$ coincides with the ring of orthomorphism fractions
$\mathcal{S}^{-1}(I\cap(E^{u})_{e})$;\newline$(iv)$ The relative uniform
closure $\overline{M}^{ru}$ in $E^{u}$ is an $(ru)$-closed order ideal of
$E^{u}$ and is bounded quasi-inversion closed.
\end{theorem}

\begin{proof}
Since $E^{u}$ is Dedekind complete, it is $(ru)$-complete, and hence
self-modulus modular in $E^{u}$ by Proposition 2. For any $f\in M,$ there
exists $h\in E^{u}$ such that $\left\vert f\right\vert =\left\vert
f\right\vert h+h.$ By Lemma 3, $0\leq h\leq\left\vert f\right\vert \in I$ and
$h\in(E^{u})_{b}=(E^{u})_{e},$ so $h\in I\cap(E^{u})_{e}.$ Therefore $M$ is
$(I\cap(E^{u})_{e})$-modulus modular and $(I\cap(E^{u})_{e})$-intermediate in
$E^{u}.$ Assertions $(i)$--$(iv)$ now follow from Theorem 9, Theorem 12,
Proposition 3, Theorem 10, and Theorem 8 exactly as in the proof of Theorem 14.
\end{proof}

\begin{corollary}
Let $E$ be an Archimedean vector lattice with universal completion $E^{u}$ and
multiplicative unit $e\in(E^{u})^{+}.$ Then every intermediate subalgebra $M$
of $E^{u}$ ($(E^{u})_{e}\subset M\subset E^{u}$) is an order ideal of $E^{u},$
is bounded inversion closed, is a ring of orthomorphism fractions of
$(E^{u})_{e},$ and has an $(ru)$-closed, bounded inversion closed order-ideal
closure $\overline{M}^{ru}$ in $E^{u}.$
\end{corollary}

\begin{proof}
Apply Theorem 15 with $I=E^{u}.$
\end{proof}

\section{The Complete Distributive Lattice of $I$-Modulus Modular Subalgebras}

Fix a self-modulus modular Archimedean $f$-algebra $A$ and an order ideal $I$
of $A,$ and let $\Phi:A\longrightarrow A_{b}^{+}$ denote the map sending each
$f\in A$ to the unique element $h=\Phi(f)\in A_{b}^{+}$ with $\left\vert
f\right\vert =\left\vert f\right\vert h+h.$ We conclude by studying the global
order structure of the collection $\mathcal{M}_{I}(A)$ of all $I$%
-intermediate, $I$-modulus modular subalgebras of $A.$ Subadditivity and
quadratic estimates for $\Phi$ allow us to identify the largest member
$A_{\mathrm{mod}}(I)=\Phi^{-1}(I),$ show that the subalgebra $\mathrm{Alg}(I)$
generated by $I$ is automatically an order ideal, and prove that
$\mathcal{M}_{I}(A)$ forms a complete distributive lattice (frame).

\begin{proposition}
\label{prop:phi-bounds} Let $A$ be a self-modulus modular Archimedean
$f$-algebra. For all $f,g\in A$ and $\alpha\in\mathbb{R},$ the map
$\Phi:A\longrightarrow A_{b}^{+}$ satisfies:\newline$(i)$ $\Phi(f+g)\leq
\Phi(f)+\Phi(g);$\newline$(ii)$ $\Phi(\alpha f)\leq n\Phi(f)$ for every
$n\in\mathbb{N}$ with $\left\vert \alpha\right\vert \leq n;$\newline$(iii)$
$\Phi(f^{2})\leq2\Phi(f);$\newline$(iv)$ $\Phi(fg)\leq2\Phi(f)+2\Phi(g).$
\end{proposition}

\begin{proof}
$(i)$ Set $x=\left\vert f\right\vert ,$ $y=\left\vert g\right\vert ,$
$h_{1}=\Phi(f),$ $h_{2}=\Phi(g),$ and $h=\Phi(x+y).$ By Lemma 3, $h_{1}%
,h_{2},h\geq0$ and $0\leq Id_{A}-\pi_{h}\leq Id_{A}.$ A direct computation
gives
\begin{align*}
\left(  Id_{A}+\pi_{x+y}\right)  \left(  h_{1}+h_{2}-h\right)   &  =\left(
h_{1}+xh_{1}+yh_{1}\right)  +\left(  h_{2}+xh_{2}+yh_{2}\right)  -(x+y)\\
&  =\left(  x+yh_{1}\right)  +\left(  y+xh_{2}\right)  -(x+y)\\
&  =yh_{1}+xh_{2}\geq0.
\end{align*}
Applying the positive orthomorphism $\left(  Id_{A}+\pi_{x+y}\right)
^{-1}=Id_{A}-\pi_{h}\geq0$ yields $h\leq h_{1}+h_{2}.$ According to
Proposition 4, $\Phi$ is monotone and since $\left\vert f+g\right\vert \leq
x+y,$ we get $\Phi(f+g)\leq\Phi(x+y)\leq\Phi(f)+\Phi(g).$

$(ii)$ Since $\left\vert \alpha f\right\vert \leq n\left\vert f\right\vert ,$
monotonicity and $(i)$ yield $\Phi(\alpha f)\leq\Phi(n\left\vert f\right\vert
)\leq n\Phi(f).$

$(iii)$ Put $x=\left\vert f\right\vert \geq0,$ $h=\Phi(f),$ and $k=\Phi
(f^{2})=\Phi(x^{2}).$ Using $\left(  Id_{A}+\pi_{x^{2}}\right)  (k)=x^{2},$ we
have
\[
\left(  Id_{A}+\pi_{x^{2}}\right)  (2h-k)=2h+2x^{2}h-x^{2}.
\]
Applying $Id_{A}+\pi_{x}$ to the right-hand side and using $\left(  Id_{A}%
+\pi_{x}\right)  (h)=x$ and
\begin{align*}
\left(  Id_{A}+\pi_{x}\right)  (x^{2}h)  &  =\left(  Id_{A}+\pi_{x}\right)
\circ\pi_{x^{2}}\left(  h\right) \\
&  =\pi_{x^{2}}\circ\left(  Id_{A}+\pi_{x}\right)  \left(  h\right) \\
&  =\pi_{x^{2}}(x)=x^{3},
\end{align*}
we obtain
\[
\left(  Id_{A}+\pi_{x}\right)  \left(  2h+2x^{2}h-x^{2}\right)  =2x+2x^{3}%
-\left(  x^{2}+x^{3}\right)  =x^{3}-x^{2}+2x.
\]
In the unital Archimedean $f$-algebra $\mathrm{Orth}(A),$ the orthomorphism
\[
T:=\pi_{x}^{2}-\pi_{x}+2Id_{A}=\left(  \pi_{x}-\frac{1}{2}Id_{A}\right)
^{2}+\frac{7}{4}Id_{A}
\]
is positive. Hence $x^{3}-x^{2}+2x=T(x)\geq0.$ Applying the positive
orthomorphism $\left(  Id_{A}+\pi_{x}\right)  ^{-1}=Id_{A}-\pi_{h}$ yields
$\left(  Id_{A}+\pi_{x^{2}}\right)  (2h-k)\geq0,$ and then applying $\left(
Id_{A}+\pi_{x^{2}}\right)  ^{-1}=Id_{A}-\pi_{k}\geq0$ gives $k\leq2h,$ that
is, $\Phi(f^{2})\leq2\Phi(f).$

$(iv)$ Since $\left(  \left\vert f\right\vert -\left\vert g\right\vert
\right)  ^{2}\geq0,$ we have $\left\vert fg\right\vert =\left\vert
f\right\vert \left\vert g\right\vert \leq\frac{1}{2}\left(  f^{2}%
+g^{2}\right)  \leq f^{2}+g^{2}.$ By monotonicity, $(i),$ and $(iii),$
\[
\Phi(fg)\leq\Phi\left(  f^{2}+g^{2}\right)  \leq\Phi(f^{2})+\Phi(g^{2}%
)\leq2\Phi(f)+2\Phi(g).
\]
\end{proof}

\begin{theorem}
Let $A$ be a self-modulus modular Archimedean $f$-algebra, and let $I$ be an
order ideal of $A.$ Define
\[
A_{\mathrm{mod}}(I):=\left\{  f\in A:\Phi(f)\in I\right\}  .
\]
Then:\newline$(i)$ $A_{\mathrm{mod}}(I)$ is simultaneously a subalgebra and an
order ideal of $A$ containing $I;$\newline$(ii)$ $A_{\mathrm{mod}}(I)$ is the
unique largest $I$-modulus modular subalgebra of $A;$\newline$(iii)$
$A_{\mathrm{mod}}(I)\cap A_{b}=I\cap A_{b};$\newline$(iv)$ If $I$ is
$(ru)$-closed in $A,$ then $A_{\mathrm{mod}}(I)$ is $(ru)$-closed in
$A;$\newline$(v)$ $A_{\mathrm{mod}}(I)=A$ if and only if $A_{b}\subset I.$
\end{theorem}

\begin{proof}
$(i)$ If $f\in I,$ then $0\leq\Phi(f)\leq\left\vert f\right\vert \in I$ by
Lemma 3, so $I\subset A_{\mathrm{mod}}(I).$ If $\left\vert g\right\vert
\leq\left\vert f\right\vert $ with $f\in A_{\mathrm{mod}}(I),$ monotonicity of
$\Phi$ gives $0\leq\Phi(g)\leq\Phi(f)\in I,$ so $g\in A_{\mathrm{mod}}(I).$
Closure under addition, scalar multiplication, and multiplication follows
directly from Proposition 5 and the fact that $I$ is an order ideal of $A.$

$(ii)$ Immediate from the definition of $I$-modulus modularity and Proposition
1$(i).$

$(iii)$ The inclusion $I\cap A_{b}\subset A_{\mathrm{mod}}(I)\cap A_{b}$
follows from $(i).$ Conversely, if $f\in A_{\mathrm{mod}}(I)\cap A_{b},$ then
$h:=\Phi(f)\in I$ and $f\in A_{b}.$ By Lemma 2, there exists $\lambda
\in\mathbb{R}^{+}$ such that $0\leq\pi_{\left\vert \overline{f}\right\vert
}\leq\lambda Id_{B}$ in $B=A/N(A)$ (here $N(A)=N_{2}(A)$). Just as in the
proof of Theorem 6, this yields $\left\vert f\right\vert h\leq\lambda h,$ so
\[
0\leq\left\vert f\right\vert =\left\vert f\right\vert h+h\leq(\lambda+1)h\in
I,
\]
and hence $f\in I.$

$(iv)$ By Theorem 8, $\overline{A_{\mathrm{mod}}(I)}^{ru}$ is an $\overline
{I}^{ru}$-modulus modular subalgebra of $A.$ When $I$ is $(ru)$-closed,
$\overline{I}^{ru}=I,$ so $(ii)$ yields $\overline{A_{\mathrm{mod}}(I)}%
^{ru}\subset A_{\mathrm{mod}}(I).$

$(v)$ Follows directly from $(iii)$ and Theorem 6.
\end{proof}

\begin{corollary}
Let $A$ be a self-modulus modular Archimedean $f$-algebra, and let $I$ be any
order ideal of $A.$ Then the subalgebra $\mathrm{Alg}(I)$ generated by $I$ in
$A$ is automatically an order ideal of $A$ and is self-modulus modular in $A.$
\end{corollary}

\begin{proof}
Since $I\subset A_{\mathrm{mod}}(I)$ and $A_{\mathrm{mod}}(I)$ is a subalgebra
of $A,$ we have $I\subset\mathrm{Alg}(I)\subset A_{\mathrm{mod}}(I).$ Thus
$\mathrm{Alg}(I)$ is an $I$-intermediate, $I$-modulus modular subalgebra of
$A.$ By Theorem 9 and Lemma 4, $\mathrm{Alg}(I)$ is an order ideal of $A$ and
is self-modulus modular in $A.$
\end{proof}

Denote by $\mathcal{M}_{I}(A)$ the collection of all $I$-intermediate,
$I$-modulus modular subalgebras of $A,$ ordered by inclusion.

\begin{theorem}
\label{thm:frame} Let $A$ be a self-modulus modular Archimedean $f$-algebra,
and let $I$ be an order ideal of $A.$ Then $\mathcal{M}_{I}(A)$ is a complete
distributive lattice (in fact, a frame) with:\newline$(i)$ Minimum element
$\mathrm{Alg}(I)$ and maximum element $A_{\mathrm{mod}}(I);$\newline$(ii)$
Arbitrary meets given by $\bigwedge_{\gamma\in\Gamma}M_{\gamma}=\bigcap
_{\gamma\in\Gamma}M_{\gamma};$\newline$(iii)$ Arbitrary joins given by
$\bigvee_{\gamma\in\Gamma}M_{\gamma}=\sum_{\gamma\in\Gamma}M_{\gamma}$ (all
finite sums of elements from $\bigcup_{\gamma\in\Gamma}M_{\gamma}$).
\end{theorem}

\begin{proof}
By Theorem 16 and Corollary 8, every $M\in\mathcal{M}_{I}(A)$ satisfies
$\mathrm{Alg}(I)\subset M\subset A_{\mathrm{mod}}(I),$ and both endpoints
belong to $\mathcal{M}_{I}(A).$

Let $\{M_{\gamma}\}_{\gamma\in\Gamma}$ be a non-empty family in $\mathcal{M}%
_{I}(A).$ By Proposition 1$(i)$--$(ii),$ $\bigcap_{\gamma\in\Gamma}M_{\gamma}$
is an $I$-intermediate, $I$-modulus modular subalgebra of $A,$ and hence is
the meet of the family.

For the join, set $S:=\sum_{\gamma\in\Gamma}M_{\gamma}.$ By Theorem 9, each
$M_{\gamma}$ is an order ideal of $A,$ so $S$ is an order ideal of $A$
containing $I.$ Since $M_{\gamma}\subset A_{\mathrm{mod}}(I)$ for every
$\gamma\in\Gamma$ and $A_{\mathrm{mod}}(I)$ is a linear subspace, we have
$S\subset A_{\mathrm{mod}}(I),$ so $S$ is $I$-modulus modular in $A.$ To see
that $S$ is closed under multiplication, let $x\in M_{\gamma_{1}}$ and $y\in
M_{\gamma_{2}}.$ Because each $M_{\gamma}$ is a subalgebra, $x^{2}\in
M_{\gamma_{1}}$ and $y^{2}\in M_{\gamma_{2}},$ whence
\[
\left\vert xy\right\vert =\left\vert x\right\vert \left\vert y\right\vert
\leq\frac{1}{2}\left(  x^{2}+y^{2}\right)  \in M_{\gamma_{1}}+M_{\gamma_{2}%
}\subset S.
\]
Since $S$ is an order ideal of $A,$ it follows that $xy\in S.$ By bilinearity,
$S$ is a subalgebra of $A,$ so $S\in\mathcal{M}_{I}(A)$ and $S=\bigvee
_{\gamma\in\Gamma}M_{\gamma}.$

Finally, because every element of $\mathcal{M}_{I}(A)$ is an order ideal of
the vector lattice $A,$ the Riesz decomposition property yields the infinite
distributive law
\[
M\cap\sum_{\gamma\in\Gamma}M_{\gamma}=\sum_{\gamma\in\Gamma}\left(  M\cap
M_{\gamma}\right)
\]
for all $M,M_{\gamma}\in\mathcal{M}_{I}(A).$
\end{proof}

\begin{example}
Let $A=C(\mathbb{R}),$ which is a self-modulus modular Archimedean $f$-algebra
with $A_{b}=C_{b}(\mathbb{R})$ and $\Phi(f)=\frac{\left\vert f\right\vert
}{1+\left\vert f\right\vert }.$\newline$(i)$ Take the order ideal of linearly
growing functions
\[
I=\left\{  f\in C(\mathbb{R}):\left\vert f(x)\right\vert \leq c(1+\left\vert
x\right\vert )\text{ for some }c>0\right\}  .
\]
Since $C_{b}(\mathbb{R})\subset I,$ we have $A_{\mathrm{mod}}(I)=C(\mathbb{R}%
),$ whereas the minimum element is the subalgebra of polynomially bounded
continuous functions:
\[
\mathrm{Alg}(I)=\left\{  f\in C(\mathbb{R}):\left\vert f(x)\right\vert \leq
c(1+\left\vert x\right\vert ^{n})\text{ for some }c>0,\;n\in\mathbb{N}%
\right\}  \subsetneq C(\mathbb{R}).
\]
$(ii)$ Take $I=C_{0}(\mathbb{R}).$ Since $\frac{\left\vert f(x)\right\vert
}{1+\left\vert f(x)\right\vert }\longrightarrow0$ as $\left\vert x\right\vert
\longrightarrow\infty$ if and only if $\left\vert f(x)\right\vert
\longrightarrow0,$ we obtain $\mathrm{Alg}(I)=A_{\mathrm{mod}}(I)=C_{0}%
(\mathbb{R}),$ so $\mathcal{M}_{C_{0}(\mathbb{R})}(C(\mathbb{R}))=\{C_{0}%
(\mathbb{R})\}.$
\end{example}

Classical descriptions of maximal ideals in intermediate subalgebras of $C(X)$
by Redlin and Watson \cite{18} and Acharyya, Chattopadhyay, and Ghosh \cite{1}
rely heavily on the Stone--\v{C}ech compactification $\beta X$ and
$z$-filters. In our unit-free setting, the frame $\mathcal{M}_{I}(A)$ and the
canonical map $\Phi:A\longrightarrow A_{b}^{+}$ replace $\beta X$ and
Stone--\v{C}ech extensions, yielding purely order-algebraic generalizations of
these results.

\begin{definition}
Let $A$ be a self-modulus modular Archimedean $f$-algebra, and let $I$ be an
order ideal of $A.$ The \emph{hull-kernel spectrum} of the frame
$\mathcal{M}_{I}(A)$ is the set $\Sigma(\mathcal{M}_{I}(A))$ of all
\emph{prime elements} of $\mathcal{M}_{I}(A),$ that is, all $P\in
\mathcal{M}_{I}(A)$ with $P\subsetneq A_{\mathrm{mod}}(I)$ such that
\[
M_{1}\cap M_{2}\subset P\implies M_{1}\subset P\text{ or }M_{2}\subset
P\quad\text{for all }M_{1},M_{2}\in\mathcal{M}_{I}(A).
\]
For each $M\in\mathcal{M}_{I}(A),$ define its \emph{hull} \[h(M):=\{P\in
\Sigma(\mathcal{M}_{I}(A)):M\subset P\}\] and its \emph{open complement}
$D(M):=\Sigma(\mathcal{M}_{I}(A))\setminus h(M).$
\end{definition}

For any ring or vector lattice $R,$ we denote by $\mathrm{Max}(R)$ the space
of maximal proper ring ideals of $R$ equipped with the hull-kernel topology.

\begin{theorem}
Let $A$ be a self-modulus modular Archimedean $f$-algebra, and let $I$ be an
order ideal of $A.$ Then:\newline$(i)$ The family $\{h(M):M\in\mathcal{M}%
_{I}(A)\}$ forms the closed sets of a $T_{0}$ topology (the \emph{hull-kernel
topology}) on $\Sigma(\mathcal{M}_{I}(A)),$ and the closed points of
$\Sigma(\mathcal{M}_{I}(A))$ are precisely the maximal proper elements
(co-atoms) of $\mathcal{M}_{I}(A)$;\newline$(ii)$ The frame $\mathcal{M}%
_{I}(A)$ is \emph{spatial}: the map $M\longmapsto D(M)$ is a frame isomorphism
from $\mathcal{M}_{I}(A)$ onto the lattice of open subsets of $\Sigma
(\mathcal{M}_{I}(A)).$ Equivalently, every $M\in\mathcal{M}_{I}(A)$ is
recovered as the hull-kernel intersection
\[
M=\bigcap_{P\in h(M)}P,\qquad\text{and in particular}\qquad\mathrm{Alg}%
(I)=\bigcap_{P\in\Sigma(\mathcal{M}_{I}(A))}P;
\]
$(iii)$ Suppose that $M\in\mathcal{M}_{I}(A)$ contains a multiplicative
identity $e$ of $A,$ and let $J$ be any proper $(ru)$-closed $\ell$-ideal (that is,
simultaneously a ring ideal and an order ideal) of $M.$ Then the intersection
of all maximal ring ideals (equivalently, maximal $\ell$-ideals) of $M$
containing $J$ equals $J:$
\[
\bigcap\left\{  \mathfrak{m}\in\mathrm{Max}(M):J\subset\mathfrak{m}\right\}
=J.
\]
\end{theorem}

\begin{proof}
$(i)$ By Theorem \ref{thm:frame}, $\mathcal{M}_{I}(A)$ is a frame with bottom
$\mathrm{Alg}(I),$ top $A_{\mathrm{mod}}(I),$ meets given by intersections,
and joins given by sums. Hence $h(\mathrm{Alg}(I))=\Sigma(\mathcal{M}%
_{I}(A)),$ $h(A_{\mathrm{mod}}(I))=\emptyset,$ and 
\[\bigcap_{\gamma\in\Gamma
}h(M_{\gamma})=h\left(  \sum_{\gamma\in\Gamma}M_{\gamma}\right)  =h\left(
\bigvee_{\gamma\in\Gamma}M_{\gamma}\right).\] By primeness of each
$P\in\Sigma(\mathcal{M}_{I}(A)),$ \[h(M_{1})\cup h(M_{2})=h(M_{1}\cap M_{2}),\]
so $\{h(M):M\in\mathcal{M}_{I}(A)\}$ defines the closed sets of a topology on
$\Sigma(\mathcal{M}_{I}(A)).$ Since $P_{1}\subset P_{2}\iff h(P_{2})\subset
h(P_{1}),$ the specialization order is opposite to inclusion; thus
$\Sigma(\mathcal{M}_{I}(A))$ is $T_{0},$ and $\{P\}=h(P)$ is closed if and
only if $P$ is maximal in $\mathcal{M}_{I}(A)\setminus\{A_{\mathrm{mod}%
}(I)\}.$

$(ii)$ From part $(i)$, the map $M\longmapsto D(M)$ is automatically
surjective (since the sets $D(M)$ define the open sets) and preserves
arbitrary joins and finite meets:
\[
D\left(  \bigvee_{\gamma\in\Gamma}M_{\gamma}\right)  =\bigcup_{\gamma\in
\Gamma}D\left(  M_{\gamma}\right)  \qquad\text{and}\qquad D\left(  M_{1}%
\wedge M_{2}\right)  =D(M_{1})\cap D(M_{2}).
\]
Therefore, to prove that it is an isomorphism, it only remains to show that it
is injective. It suffices to show that for every $M\in\mathcal{M}_{I}(A)$ and
every $f\in A_{\mathrm{mod}}(I)\setminus M,$ there exists $P\in h(M)$ with
$f\notin P.$ Consider the non-empty family
\[
\mathcal{F}_{f}:=\left\{  N\in\mathcal{M}_{I}(A):M\subset N\text{ and }f\notin
N\right\}  .
\]
If $\{N_{\alpha}\}_{\alpha\in\Lambda}$ is a chain in $\mathcal{F}_{f},$ then
$N:=\bigcup_{\alpha\in\Lambda}N_{\alpha}$ is a subalgebra satisfying $I\subset
M\subset N\subset A_{\mathrm{mod}}(I)=\Phi^{-1}(I)$ and $f\notin N,$ so
$N\in\mathcal{F}_{f}.$ By Zorn's Lemma, $\mathcal{F}_{f}$ admits a maximal
element $P.$ To see that $P\in\Sigma(\mathcal{M}_{I}(A)),$ let $M_{1},M_{2}%
\in\mathcal{M}_{I}(A)$ satisfy $M_{1}\not\subset P$ and $M_{2}\not\subset
P.$ By maximality of $P$ in $\mathcal{F}_{f},$ we have $f\in P\vee M_{1}$ and
$f\in P\vee M_{2}.$ Applying the infinite distributive law of Theorem
\ref{thm:frame} gives
\[
f\in(P\vee M_{1})\wedge(P\vee M_{2})=P\vee(M_{1}\wedge M_{2}).
\]
Since $f\notin P,$ we cannot have $M_{1}\cap M_{2}=M_{1}\wedge M_{2}\subset
P.$ Hence $P\in\Sigma(\mathcal{M}_{I}(A)),$ proving $M=\bigcap_{P\in h(M)}P.$
Setting $M=\mathrm{Alg}(I)$ yields \[\mathrm{Alg}(I)=\bigcap_{P\in
\Sigma(\mathcal{M}_{I}(A))}P.\] Now suppose two subalgebras $M_{1},M_{2}%
\in\mathcal{M}_{I}(A)$ have the same image: $D(M_{1})=D(M_{2}).$ It follows
that $h(M_{1})=h(M_{2}),$ and consequently $M_{1}=M_{2}.$

$(iii)$ By Theorem \ref{thm:ideal-f}, $M$ is an order ideal of $A.$ Since $J$
is an $(ru)$-closed $\ell$-ideal of $M,$ it follows from \cite[Theorem 60.2]{16}
that the quotient $M/J$ is an Archimedean $f$-algebra with multiplicative
identity $e+J.$ Moreover, $M$ is self-modulus modular by Lemma
\ref{lem:inter-self}, so $M/J$ is self-modulus modular by Proposition
\ref{prop:perm}$(iv)$ and hence bounded inversion closed by Proposition
\ref{prop:unital-bic}. Every unital, bounded inversion closed Archimedean
$f$-algebra is semisimple (the intersection of its maximal ring ideals is
$\{0\}$; see \cite{13}), and its maximal ring ideals coincide with its maximal
$\ell$-ideals \cite{15}. Pulling back along the canonical quotient
homomorphism $M\longrightarrow M/J$ gives $\bigcap\{\mathfrak{m}%
\in\mathrm{Max}(M):J\subset\mathfrak{m}\}=J.$
\end{proof}

\begin{theorem}
Let $A$ be a self-modulus modular Archimedean $f$-algebra, let $I$ be an order
ideal of $A,$ and let $M\in\mathcal{M}_{I}(A).$ For any proper order ideal
$\mathfrak{n}$ of $I\cap A_{b},$ define
\[
\mathfrak{m}_{M}^{\mathfrak{n}}:=\left\{  f\in M:\Phi(fg)\in\mathfrak{n}\text{
for all }g\in M\right\}  .
\]
Then:\newline$(i)$ $\mathfrak{m}_{M}^{\mathfrak{n}}$ is simultaneously a ring
ideal and an order ideal (that is, an $\ell$-ideal) of $M$;\newline$(ii)$
Assume further that $A$ has a multiplicative identity $e$ and $I=A_{b}$ (so
$A_{b}\subset M\subset A$). Then the map $\Psi:\mathrm{Max}(M)\longrightarrow
\mathrm{Max}(A_{b})$ sending each $\mathfrak{m}\in\mathrm{Max}(M)$ to the
unique maximal ideal $\mathfrak{n}\in\mathrm{Max}(A_{b})$ containing the prime
$\ell$-ideal $\mathfrak{m}\cap A_{b}$ (with $\Psi(\mathfrak{m})=\mathfrak{m}%
\cap A_{b}$ whenever $M/\mathfrak{m}\cong\mathbb{R}$) is a homeomorphism (both
spaces equipped with the hull-kernel topology), whose inverse is
$\mathfrak{n}\longmapsto\mathfrak{m}_{M}^{\mathfrak{n}}.$
\end{theorem}

\begin{proof}
$(i)$ Observe first that $\Phi(fg)\in I\cap A_{b}$ for all $f,g\in M$ because
$M$ is $I$-modulus modular and $\Phi(M)\subset A_{b}$ (Lemma
\ref{lem:h-bounds}). If $\left\vert f_{1}\right\vert \leq\left\vert
f_{2}\right\vert $ in $M$ with $f_{2}\in\mathfrak{m}_{M}^{\mathfrak{n}},$ then
$\left\vert f_{1}g\right\vert \leq\left\vert f_{2}g\right\vert $ for every
$g\in M,$ so monotonicity of $\Phi$ (Proposition \ref{prop:lipschitz}) yields
$0\leq\Phi(f_{1}g)\leq\Phi(f_{2}g)\in\mathfrak{n};$ since $\mathfrak{n}$ is an
order ideal of $I\cap A_{b},$ we get $f_{1}\in\mathfrak{m}_{M}^{\mathfrak{n}%
}.$ Closure under addition and scalar multiplication follows similarly from
subadditivity and scalar domination of $\Phi$ (Proposition
\ref{prop:phi-bounds}$(i)$--$(ii)$). For ring ideal absorption, if
$f\in\mathfrak{m}_{M}^{\mathfrak{n}}$ and $u,g\in M,$ then $ug\in M$ and
$\Phi((uf)g)=\Phi(f(ug))\in\mathfrak{n},$ so $uf\in\mathfrak{m}_{M}%
^{\mathfrak{n}}.$

$(ii)$ When $e\in A_{b}\subset M,$ both $A_{b}$ and $M$ are bounded inversion
closed unital Archimedean $f$-algebras (by Proposition \ref{prop:unital-bic}
and Theorem \ref{thm:almost-ideal-self}), so their maximal ring ideals
coincide with their maximal $\ell$-ideals \cite{13, 15}.

Let $\mathfrak{m}\in\mathrm{Max}(M).$ Since $M$ is a unital, bounded inversion
closed Archimedean $f$-algebra, $\mathfrak{m}$ is an $\ell$-ideal of $M$ by
\cite{15}. Being a prime ring ideal of the commutative algebra $M,$
$\mathfrak{m}$ is a prime $\ell$-ideal of $M,$ and hence $\mathfrak{p}%
:=\mathfrak{m}\cap A_{b}$ is a prime $\ell$-ideal of the unital, bounded
inversion closed Archimedean $f$-algebra $A_{b}$ with $e\notin\mathfrak{p}.$
By Zorn's Lemma, $\mathfrak{p}$ is contained in at least one maximal ideal
$\mathfrak{n}\in\mathrm{Max}(A_{b}).$ To see that $\mathfrak{n}$ is unique,
suppose $\mathfrak{n}_{1},\mathfrak{n}_{2}\in\mathrm{Max}(A_{b})$ both contain
$\mathfrak{p}$ and $\mathfrak{n}_{1}\neq\mathfrak{n}_{2}.$ Pick $u\in
\mathfrak{n}_{1}\setminus\mathfrak{n}_{2}$ and $v\in\mathfrak{n}_{2}%
\setminus\mathfrak{n}_{1}.$ Because $A_{b}$ is unital and bounded inversion
closed, $\mathfrak{n}_{1}$ and $\mathfrak{n}_{2}$ are $\ell$-ideals of $A_{b}$
\cite{15}, so $\left\vert u\right\vert \in\mathfrak{n}_{1}\setminus
\mathfrak{n}_{2}$ and $\left\vert v\right\vert \in\mathfrak{n}_{2}%
\setminus\mathfrak{n}_{1}.$ Setting $w:=(\left\vert u\right\vert -\left\vert
v\right\vert )^{+}\in\mathfrak{n}_{1}$ and $z:=(\left\vert v\right\vert
-\left\vert u\right\vert )^{+}\in\mathfrak{n}_{2},$ we have $w\wedge z=0$ and
therefore $wz=0\in\mathfrak{p}.$ Since $\mathfrak{p}$ is prime, either
$w\in\mathfrak{p}\subset\mathfrak{n}_{2}$ (which yields $\left\vert
u\right\vert \leq\left\vert v\right\vert +w\in\mathfrak{n}_{2},$ a
contradiction) or $z\in\mathfrak{p}\subset\mathfrak{n}_{1}$ (which yields
$\left\vert v\right\vert \leq\left\vert u\right\vert +z\in\mathfrak{n}_{1},$ a
contradiction). Thus $\mathfrak{n}_{1}=\mathfrak{n}_{2},$ so $\Psi
(\mathfrak{m}):=\mathfrak{n}$ is well-defined (and if $M/\mathfrak{m}%
\cong\mathbb{R},$ then $A_{b}/(\mathfrak{m}\cap A_{b})$ embeds into
$\mathbb{R}$ as a unital subalgebra, so $\mathfrak{m}\cap A_{b}$ is already
maximal in $A_{b}$ and $\Psi(\mathfrak{m})=\mathfrak{m}\cap A_{b}$). For any
$f\in\mathfrak{m}$ and $g\in M,$ we have $fg\in\mathfrak{m},$ hence
$\left\vert fg\right\vert \in\mathfrak{m},$ and $0\leq\Phi(fg)\leq\left\vert
fg\right\vert $ (Lemma \ref{lem:h-bounds}) implies $\Phi(fg)\in\mathfrak{m}%
\cap A_{b}\subset\mathfrak{n}.$ Thus $\mathfrak{m}\subset\mathfrak{m}%
_{M}^{\mathfrak{n}}.$ Because $\Phi(e)=\frac{e}{e+e}=\frac{1}{2}%
e\notin\mathfrak{n},$ we have $e\notin\mathfrak{m}_{M}^{\mathfrak{n}},$ so
maximality of $\mathfrak{m}$ forces $\mathfrak{m}=\mathfrak{m}_{M}%
^{\mathfrak{n}}.$

Conversely, fix $\mathfrak{n}\in\mathrm{Max}(A_{b}).$ If $f\in\mathfrak{m}%
_{M}^{\mathfrak{n}}\cap A_{b},$ taking $g=e\in M$ gives $\Phi(f)\in
\mathfrak{n}.$ Since $f\in\mathfrak{m}_{M}^{\mathfrak{n}}\cap A_{b},$ there
exists $\lambda\in\mathbb{R}^{+}$ such that $\left\vert f\right\vert
\leq\lambda e.$ As $\Phi(f)=\left\vert f\right\vert \left(  \left\vert
f\right\vert +e\right)  ^{-1},$ it follows that $\left\vert f\right\vert
\leq(\lambda+1)\Phi(f).$ Because $\Phi(f)\in\mathfrak{n},$ we deduce that
$f\in\mathfrak{n},$ and so $\mathfrak{m}_{M}^{\mathfrak{n}}\cap A_{b}%
\subset\mathfrak{n}.$ To see that $\mathfrak{m}_{M}^{\mathfrak{n}}$ is maximal
in $M,$ let $f\in M\setminus\mathfrak{m}_{M}^{\mathfrak{n}}$ and choose
$g\in M$ with $\Phi(fg)\notin\mathfrak{n}.$ Since $\mathfrak{n}$ is a maximal
$\ell$-ideal of $A_{b}$ and $A_{b}/\mathfrak{n}\cong\mathbb{R},$ there exists
$\delta>0$ such that $u:=\left(  \Phi(fg)-\frac{\delta}{2}e\right)  ^{+}%
\notin\mathfrak{n}.$ Put $w:=\left(  e-\frac{2}{\delta}\Phi(fg)\right)
^{+}\in A_{b}.$ Then $u\wedge w=0,$ so for every $k\in M$ we have $u\wedge
w\left\vert k\right\vert =0$ in the $f$-algebra $A,$ and hence $u\wedge
\Phi(wk)=0$ (as $0\leq\Phi(wk)\leq w\left\vert k\right\vert $). Because
$\mathfrak{n}$ is a prime order ideal of $A_{b}$ and $u\notin\mathfrak{n},$ it
follows that $\Phi(wk)\in\mathfrak{n}$ for all $k\in M,$ that is,
$w\in\mathfrak{m}_{M}^{\mathfrak{n}}.$ Meanwhile, $e-w=e\wedge\left(
\frac{2}{\delta}\Phi(fg)\right)  \leq\frac{2}{\delta}\Phi(fg),$ so
$\frac{\delta}{2}(e-w)\leq\Phi(fg)\leq\left\vert fg\right\vert ,$ and hence
$e-w$ belongs to the $\ell$-ideal $\langle f\rangle_{M}$ generated by $f$ in
$M.$ Therefore $e=(e-w)+w\in\langle f\rangle_{M}+\mathfrak{m}_{M}%
^{\mathfrak{n}},$ which proves that $\mathfrak{m}_{M}^{\mathfrak{n}}%
\in\mathrm{Max}(M)$ with $\mathfrak{m}_{M}^{\mathfrak{n}}\cap A_{b}%
\subset\mathfrak{n},$ and hence $\Psi(\mathfrak{m}_{M}^{\mathfrak{n}%
})=\mathfrak{n}$ by uniqueness of $\mathfrak{n}.$

Thus $\Theta:\mathrm{Max}(A_{b})\longrightarrow\mathrm{Max}(M),$
$\Theta(\mathfrak{n})=\mathfrak{m}_{M}^{\mathfrak{n}},$ is a bijection with
inverse $\Psi.$ Moreover, for any subset $E\subset M,$ setting $F:=\{\Phi
(fg):f\in E,\;g\in M\}\subset A_{b},$ we have
\[
\Theta^{-1}\left(  \{\mathfrak{m}\in\mathrm{Max}(M):E\subset\mathfrak{m}%
\}\right)  =\left\{  \mathfrak{n}\in\mathrm{Max}(A_{b}):F\subset
\mathfrak{n}\right\}  ,
\]
so $\Theta$ is continuous in the hull-kernel topology. Since $\mathrm{Max}%
(A_{b})$ and $\mathrm{Max}(M)$ are compact Hausdorff spaces \cite{13},
$\Theta$ is a homeomorphism, and therefore so is its inverse $\Psi.$
\end{proof}

\begin{remark}
For an $(ru)$-complete unital Archimedean $f$-algebra $A,$ the bounded
subalgebra $A_{b}$ is an $(ru)$-complete Archimedean $f$-algebra with strong
order unit $e,$ and hence is isomorphic to $C(\mathrm{Max}(A_{b}))$ by the
Kakutani--Krein representation theorem; thus Theorem 19 $(ii)$ directly
generalizes the homeomorphism
\[
\mathrm{Max}(M)\cong\mathrm{Max}(C_{b}(X))\cong\mathrm{Max}(C(\beta
X))\cong\beta X
\]
of Redlin and Watson \cite[Theorem 4]{18}.
\end{remark}


\begin{thebibliography}{99}

\bibitem {1}Acharyya, S.K., Chattopadhyay, K.C., Ghosh, D.P.: On a class of
subalgebras of $C(X)$ and the intersection of their maximal ideals. Proc.
Amer. Math. Soc. 125, 611--615 (1997)

\bibitem {2}Aliabad, A.R., Parsinia, M.: Remarks on subrings of $C(X)$ of the
form $I+C^{\ast}(X).$ Quaestiones Math. 40, 63--73 (2017).

\bibitem {3}Aliprantis, C.D., Burkinshaw, O.: Positive operators, Springer,
Dordrecht (2006).

\bibitem {4}Bernau, S. J., Huijsmans, C. B.: Almost $f$-algebras and
$d$-algebras, Math. Proc. Cambridge Philos. Soc. 107, 287--308 (1990).

\bibitem {5}Boulabiar, K.: Intermediate algebras in Archimedean semiprime
$f$-algebras. Positivity 29, 41 (2025).

\bibitem {6}Boulabiar, K., Souissi, R.: Order-to-ring ideals via
submultiplicative lattice seminorms in lattice-ordered algebras.
arXiv:2606.20618v1 (2026).

\bibitem {7}De Pagter, B.: $f$-algebras and Orthomorphisms, PhD. Thesis,
Leiden (1981).

\bibitem {8}Dom\'{\i}nguez, J.M., G\'{o}mez-P\'{e}rez, J., Mulero, M.A.:
Intermediate algebras between $C^{\ast}(X)$ and $C(X)$ as rings of fractions
of $C^{\ast}(X).$ Topology Appl. 77, 115--130 (1997)

\bibitem {9}Dom\'{\i}nguez, J.M., Mulero, M.A.: Intermediate algebras in
$f$-algebras with bounded inversion. Positivity 30, 54 (2026).

\bibitem {10}Dom\'{\i}nguez, J.M.: On maximal solid subspaces of intermediate
algebras in $C(X)$. Positivity 28, 53 (2024)

\bibitem {11}Hager, A.W., Nanzetta, P., Plank, D.: Inversion in a class of
lattice-ordered algebras. Colloq. Math. 22, 225--234 (1972).

\bibitem {12}Henriksen, M., Isbell, S., Johnson, D.G.: Residue class fields of
lattice-ordered algebras. Fund. Math. 50, 107--117 (1961).

\bibitem {13}Henriksen, M., Johnson, D.G.: On the structure of a class of
archimedean lattice-ordered algebras. Fund. Math. 50, 73--94 (1961).

\bibitem {14}Huijsmans, C.B., de Pagter, B.: Subalgebras and Riesz subspaces
of an $f$-algebra. Proc. London Math. Soc. 48, 161--174 (1984)

\bibitem {15}Huijsmans, C.B., de Pagter, B.: Ideal theory in $f$-algebras.
Trans. Amer. Math. Soc. 269, 225--245 (1982)

\bibitem {16}Luxemburg, W.A.J., Zaanen, A.C.: Riesz Spaces I. North-Holland,
Amsterdam (1971).

\bibitem {17}Plank, D.: On a class of subalgebras of $C(X)$ with applications
to $\beta X-X.$ Fund. Math. 64, 41--54 (1969).

\bibitem {18}Redlin, L., Watson, S.: Maximal ideals in subalgebras of $C(X)$.
Proc. Amer. Math. Soc. 100, 763--766 (1987).
\end{thebibliography}
\end{document}